\documentclass[11pt,reqno]{amsart}
\usepackage[a4paper,margin=26mm]{geometry}
\usepackage{amsmath,amssymb,amsthm,mathtools,booktabs,microtype}
\usepackage[hidelinks]{hyperref}
\hypersetup{pdftitle={On the APN property of x\textasciicircum(2\textasciicircum t-1) over F(2\textasciicircum n)},
pdfauthor={Kaimin Cheng},
pdfsubject={APN classification with exact finite certificates}}
\allowdisplaybreaks
\newtheorem{theorem}{Theorem}[section]
\newtheorem{proposition}[theorem]{Proposition}
\newtheorem{lemma}[theorem]{Lemma}
\newtheorem{corollary}[theorem]{Corollary}
\theoremstyle{remark}

\newcommand{\C}{\mathbb C}
\newcommand{\Z}{\mathbb Z}
\newcommand{\F}{\mathbb F}
\newcommand{\Q}{\mathbb Q}
\newcommand{\Fr}{\operatorname{Fr}}
\newcommand{\Fix}{\operatorname{Fix}}
\newcommand{\Tr}{\operatorname{Tr}}
\newcommand{\Gal}{\operatorname{Gal}}
\newcommand{\GL}{\operatorname{GL}}

\newcommand{\Bc}{\mathrm B_c}

\newcommand{\PrimeCertificateCount}{2864}
\newcommand{\PrimeCertificateDegreeCount}{122}
\newcommand{\PrimeCertificateMaxDegree}{769}
\newcommand{\PrimeRootEquationCount}{8613}
\newcommand{\CompositeCertificateCount}{203}
\newcommand{\CompositeCertificateDegreeCount}{129}
\newcommand{\CompositeCertificateMaxDegree}{1799}
\newcommand{\CompositeRootEquationCount}{610}
\newcommand{\MainCertificateCount}{3067}
\newcommand{\MainRootEquationCount}{9223}
\newcommand{\ExampleCertificateCount}{19}
\newcommand{\ExampleRootEquationCount}{57}
\newcommand{\ExampleCertificateMaxDegree}{351}
\newcommand{\DistinctFieldModulusCount}{259}
\newcommand{\FiniteCertificateCount}{\PrimeCertificateCount}
\newcommand{\FiniteMaxDegree}{\PrimeCertificateMaxDegree}

\newcommand{\Fib}{\operatorname{Fib}}
\DeclareTextSymbolDefault{\textsection}{OMS}
\numberwithin{equation}{section}
\title[The APN property of $x^{2^t-1}$]{On the APN property of $x^{2^t-1}$ over $\F_{2^n}$}
\author{Kaimin Cheng}
\address{School of Mathematical Sciences, China West Normal University, Nanchong 637002, P. R. China}
\email{ckm20@126.com}

\author{Jie Hu}
\address{School of Mathematical Sciences, China West Normal University, Nanchong 637002, P. R. China}
\email{2629664270@qq.com}
\date{\today}
\begin{document}

\begin{abstract}
Let $n\ge3$ be an odd integer and let $t$ be a positive integer with $2\le t<n$. Let $\mathbb F_{2^n}$ be
the finite field with $2^n$ elements. In this paper, we prove that the power function $x^{2^t-1}$ is almost perfect nonlinear over
$\mathbb F_{2^n}$ if and only if $t\in\{2,(n+1)/2,n-1\}$. Together with G\"olo\u{g}lu's even-degree result, this settles a conjecture of Blondeau, Canteaut and Charpin proposed in 2010.
\end{abstract}

\maketitle

\section{Introduction}\label{sec:introduction}

Differential uniformity measures how often an input difference
produces a prescribed output difference. It is one of the basic
criteria used to study substitution boxes and their resistance to
differential cryptanalysis~\cite{Nyberg}.
For a positive integer $n$, let $K=\F_{2^n}$.
For a function $F:K\to K$, define its \emph{differential uniformity} by
\[
\Delta(F)=\max_{a\in K^*,\,b\in K}
\#\{x\in K:F(x+a)+F(x)=b\}.
\]
The solutions occur in pairs $x,x+a$, so $\Delta(F)\ge2$.
Functions attaining this minimum are called \emph{almost perfect
nonlinear} (APN). Their study connects cryptographic functions with
finite fields, coding theory and finite geometry; see
Carlet~\cite{CarletBook} for a systematic survey.

Constructing APN functions and determining the parameters for which
a given family is APN are basic problems in this subject.
Power functions $x\mapsto x^d$ form a particularly accessible class.
For $a\ne0$, the identity
\[
(x+a)^d+x^d
=a^d\bigl((x/a+1)^d+(x/a)^d\bigr)
\]
shows that, for power functions, it suffices to consider
the derivative with input difference $a=1$.
Nevertheless, the number of solutions of $(x+1)^d+x^d=b$
depends on the arithmetic relationship between the exponent $d$
and the extension degree $n$. The classical Gold, Kasami,
Welch, Niho, inverse and Dobbertin families illustrate the different
arithmetic forms that can occur. Further questions about APN power
functions and their exponents are studied in~\cite{APNPower2022}.

In this paper, we consider the family
\[
F_t(x)=x^{2^t-1},\qquad n\ge3,\quad 2\le t<n.
\]
The family contains the cubic function at $t=2$
and, up to squaring the output, the inverse function
at $t=n-1$. For odd $n$, the member with $t=(n+1)/2$ is the
inverse permutation of the Gold function $x^{2^t+1}$,
since
$(2^t-1)(2^t+1)\equiv1\pmod{2^n-1}$.
These three parameters give known APN functions when $n$ is odd.
The family also contains
functions with larger differential uniformity, so determining its
APN members is part of a broader study of how the differential
spectrum changes with the exponent.

Blondeau, Canteaut and Charpin~\cite{BCC} expressed these spectra
through the roots of linearized trinomials and established a
relation between the parameters $t$ and $n-t+1$. They determined
the spectrum for $t=3$ and its reflected parameter $t=n-2$,
and analyzed parameters near $n/2$.
Blondeau and Perrin~\cite{BP} extended the spectrum
calculations, including the paired parameters $(n-1)/2$ and
$(n+3)/2$ for odd $n$, using root counts for trinomials and
Kloosterman sums. A geometric result of Aubry and
Rodier~\cite[Theorem~9]{AubryRodier} shows that
$\Delta(F_t)>4$ when $t\ge3$ and
$2^t-1<2^{n/4}+4.6$. These results give several ways of excluding
the APN property, but the conditions depend on the relation between
$n$ and $t$.

BBlondeau, Canteaut and Charpin conjectured that the familiar
examples listed above are the only APN members of this family.
The conjecture already appears in their ISIT 2010
paper~\cite[Conjecture~2]{BCC2010} and is also stated
in their 2011 journal article~\cite[Conjecture~1]{BCC}. G\"olo\u{g}lu~\cite{Gologlu}
proved the conjecture for even $n$, when only $t=2$ is possible.
The odd-degree assertion is the main result of this paper.

\begin{theorem}\label{thm:global-odd}
Let $n\ge3$ be odd and let $2\le t<n$. Then $F_t$ is APN on
$\F_{2^n}$ if and only if
\begin{equation}\label{eq:allowed}
t\in\{2,(n+1)/2,n-1\}.
\end{equation}
\end{theorem}

Together with G\"olo\u{g}lu's result, this gives the classification
in every degree.

\begin{corollary}\label{cor:all-degrees}
Let $n\ge3$ and $2\le t<n$. Then $F_t$ is APN on $\F_{2^n}$
if and only if either $t=2$, or $n$ is odd and
$t\in\{(n+1)/2,n-1\}$.
\end{corollary}

Our interest in this problem was partly motivated by our earlier
work~\cite{ChengHuWelch} on the distribution of subspace sums
of the Welch function $x^{2^m+3}$ over $\F_{2^{2m+1}}$.
Studying related sums over three-dimensional subspaces led us to
count independent triples in kernels of linearized polynomials.
The argument below develops that counting problem directly.

The main difficulty in proving the conjecture is to control
$n$ and $t$ simultaneously.
For fixed $t\ge3$, existing geometric methods exclude the
APN property for sufficiently large $n$.
These degree-dependent bounds do not cover all parameters
when $t$ grows with $n$.
Our approach is to replace the dependence on this large
degree by a dependence on the size of a short congruence
relation between $n$ and $t$.

Our starting point is the connection between differential
equations and linearized polynomials established in~\cite{BCC}.
For $x\notin\{0,1\}$, we have
\[
F_t(x+1)+F_t(x)=\frac{x^{2^t}+x}{x^2+x}.
\]
Hence, for such $x$, the equation
$F_t(x+1)+F_t(x)=b$ is equivalent to the linearized equation
$x^{2^t}+bx^2+(b+1)x=0$.
By a suitable scaling of the variable, as explained in
Section~\ref{sec:trace}, it suffices to find $c\in K^*$ for
which the $\F_2$-vector space
\[
V_{t,c}=\{z\in K:z^2+z=cz^{2^t}\}
\]
has dimension at least three. Indeed, the existence of such
a kernel ensures that a derivative equation of $F_t$ has
at least six distinct solutions.
This leads us to count ordered linearly independent triples
in the spaces $V_{t,c}$. Writing
$k_c=\dim_{\F_2}V_{t,c}$, we define
\[
M(n,t)=\sum_{c\in K^*}
(2^{k_c}-1)(2^{k_c}-2)(2^{k_c}-4).
\]
Thus, to show that $F_t$ is not APN, it suffices to prove
that $M(n,t)>0$.

The key idea is to estimate $M(n,t)$ by exploiting a short
signed congruence
\[
rt\equiv\pm s\pmod n,
\]
where $r$ and $s$ are positive integers chosen to be small
relative to $n$.
Such a relation allows us to replace the $rt$-th iterate
of the $2$-power Frobenius by its $s$-th iterate or the
inverse of that iterate.
For a relation satisfying the hypotheses of
Theorem~\ref{thm:signed}, we construct a smooth,
geometrically connected affine cover of dimension $r$,
whose defining equations and total compactly supported
Betti number depend only on $r$ and $s$, rather than
directly on $n$ and $t$.
Using the coprimality of $r$ and $s$, we combine a rotation
of the parameters with Frobenius to obtain a finite
purely inseparable modification $Y'$ of the cover and an
endomorphism $\Theta:Y'\to Y'$ satisfying $\Theta^r=\Fr_2$,
where $\Fr_2$ denotes the $2$-power Frobenius.
The congruence relating $n$ and $t$ then gives the fixed-point
identity $M(n,t)=\#\Fix(\Theta^n)$, where $\Fix(\Theta^n)$
denotes the set of geometric fixed points of $\Theta^n$.

Fixed-point estimates for roots of Frobenius have appeared
in other contexts. In their study of equations in Suzuki
groups, Bandman et al.~\cite[Theorem~3.6]{BGGKPP}
obtained such an estimate for a surface equipped with
an endomorphism whose square is Frobenius.
In our setting, the relation $\Theta^r=\Fr_2$, together
with the usual weight bounds, would yield an error term
of order $2^{n(1-1/(2r))}$. A key step in our proof is to improve this estimate to
a square-root error term by establishing a cancellation
principle in the alternating cohomological trace. For this purpose, we establish a fixed-point trace
formula for every sufficiently large power of $\Theta$.
The integrality of these alternating traces forces the
signed multiplicities of the eigenvalues of $\Theta^*$
to be Galois-invariant.
A reciprocal polynomial identity then shows that, for each
Frobenius weight $w$, these eigenvalues, counted with their
signed multiplicities, form complete orbits under
multiplication by roots of unity of order $r/\gcd(r,w)$.
Since the congruence and $\gcd(r,s)=1$ imply
$\gcd(r,n)=1$, the contribution of every weight not divisible
by $r$ vanishes. Consequently, we obtain the square-root
error estimate
\[
M(n,t)=2^n+O_{r,s}(2^{n/2}).
\]
Theorem~\ref{thm:general} establishes this cancellation
principle in a general setting, independently of its
application to APN functions.
Combined with explicit Betti number bounds, it yields
the sufficient condition
\[
n>24r+18s+22
\]
for $F_t$ not to be APN. The linear dependence of this sufficient bound on $r$
and $s$ is crucial for the subsequent lattice argument.

It remains to show that suitable short congruences exist
for all but finitely many of the parameters under
consideration. We treat prime and composite extension
degrees separately.

For prime $n$, a two-dimensional lattice argument based
on Minkowski's theorem provides a short primitive
congruence relation. This enables us to exclude all
forbidden parameters whenever $n\ge911$, leaving only
finitely many prime-degree cases.

The composite-degree case presents an additional difficulty:
a common divisor of the coordinates of a short lattice vector
may not be invertible modulo $n$, so dividing out this
common divisor need not preserve the congruence.
To overcome this difficulty, we introduce an automorphism
of finite order that retains the information carried by
the common divisor, and extend the cancellation principle
to joint traces over a cyclotomic coefficient field
unramified at $2$.
Together with restriction to proper subfields and explicit
constructions of short congruences, this allows us to
show that, if a counterexample exists, its least odd
extension degree cannot exceed $24\,244$.

The remaining finite cases are settled by explicit
certificates consisting of irreducible binary polynomials
and linearly independent roots of the corresponding
linearized equations. The main classification requires
$3067$ such certificates, all of which can be checked
by exact arithmetic.
Section~\ref{sec:global-completion} describes the finite
verification and its role in the proof.
The complete certificate data and deterministic verification
programs are supplied in the companion computational repository.

The paper is organized as follows.
Section~\ref{sec:trace} develops the kernel formulation and the
trace estimate. Sections~\ref{sec:covers} and
\ref{sec:general-noncoprime} construct the covers and prove the
signed counting criteria. Sections~\ref{sec:prime} and
\ref{sec:global-reduction} give the prime and composite reductions;
Section~\ref{sec:global-completion} completes the proof by exact
certificates. The geometric monodromy and curve calculations are
proved in Appendices~\ref{app:monodromy} and \ref{app:curve}.
Appendix~\ref{sec:examples} gives examples that explain the role of
primitive and nonprimitive congruences.

\section{Linearized kernels and weight cancellation}\label{sec:trace}

\subsection{Linearized kernels}

For a monomial $F(x)=x^e$ and $a\ne0$,
\[
F(x+a)+F(x)=a^e\bigl(F(x/a+1)+F(x/a)\bigr).
\]
Thus it is enough to study the derivative with input difference one.
For the family $F_t$, the identity
\[
F_t(x+1)+F_t(x)=\frac{x^{2^t}+x}{x^2+x}
\qquad(x\notin\{0,1\})
\]
relates derivative equations to kernels of linearized polynomials.
We use the kernel formulation of Blondeau, Canteaut and
Charpin~\cite{BCC} in the following form.

For $c\in\F_{2^n}^*$, define
\begin{equation*}
V_{t,c}=\{z\in\F_{2^n}:z^2+z=cz^{2^t}\}.
\end{equation*}
Since the defining equation is linearized, $V_{t,c}$ is an
$\F_2$-vector space. We write $k_c=\dim_{\F_2}V_{t,c}$. 
An ordered triple of linearly independent vectors over $\F_2$
is called a \emph{$3$-frame}, or simply a \emph{frame}
throughout this paper. Define
\begin{equation}\label{eq:frame-count}
M(n,t)=\sum_{c\in\F_{2^n}^*}
(2^{k_c}-1)(2^{k_c}-2)(2^{k_c}-4).
\end{equation}
The three factors count the successive choices of a frame in
$V_{t,c}$. In particular, $M(n,t)$ is a nonnegative integer, and
it is positive exactly when some $V_{t,c}$ contains a frame.
The following lemma converts that sufficient condition into a
failure of the APN property and records the reflection used later.

\begin{lemma}\label{lem:bridge}
If $M(n,t)>0$, then $F_t$ is not APN.
Moreover, for $t'=n-t+1$ and every $c\in\F_{2^n}^*$,
we have
\[
\dim_{\F_2} V_{t',c^{2^{t'}}}
=\dim_{\F_2} V_{t,c}.
\]
Consequently,
\[
M(n,t)=M(n,t').
\]
\end{lemma}

\begin{proof}
Suppose that $M(n,t)>0$. Then there exists
$c\in\F_{2^n}^*$ such that $\dim_{\F_2}V_{t,c}\ge3$.
Choose $0\ne z_0\in V_{t,c}$.
Since $c\ne0$, we have $1\notin V_{t,c}$, so
$b=z_0/(z_0+1)$ is well defined.
Substituting $z=z_0x$ and using
$cz_0^{2^t}=z_0^2+z_0$, we obtain
\[
z_0^{-1}V_{t,c}
=\ker(X^{2^t}+bX^2+(b+1)X).
\]
This kernel contains at least eight elements, including
zero and one. The remaining elements give at least six
distinct solutions of
\[
F_t(x+1)+F_t(x)
=\frac{x^{2^t}+x}{x^2+x}=b.
\]
Hence $F_t$ is not APN on $\F_{2^n}$.

We now prove the reflection identity.
Put $t'=n-t+1$ and consider the nondegenerate trace pairing
$\langle x,y\rangle=\Tr_{\F_{2^n}/\F_2}(xy)$ on $\F_{2^n}$.
Let $S$ be the $\F_2$-linear operator defined by
\[
S(x)=x^2+x+cx^{2^t}.
\]
By the invariance of the trace under Frobenius, we have
\[
\langle S(x),y\rangle
=\Tr_{\F_{2^n}/\F_2}
   \bigl(x^2y+xy+cx^{2^t}y\bigr)=\Tr_{\F_{2^n}/\F_2}
   \bigl(x(y^{2^{n-1}}+y+(cy)^{2^{n-t}})\bigr).
\]
Thus the adjoint operator of $S$ is given by
\[
S^*(y)=y^{2^{n-1}}+y+(cy)^{2^{n-t}}.
\]
Squaring both sides and using $y^{2^n}=y$, we obtain
$(S^*(y))^2
=y^2+y+c^{2^{t'}}y^{2^{t'}}$.
Since squaring is an automorphism of $\F_{2^n}$,
it follows that $\ker S^*=V_{t',c^{2^{t'}}}$.
An operator and its adjoint with respect to a nondegenerate
pairing have the same rank. Hence
\[
\dim_{\F_2}V_{t,c}
=\dim_{\F_2}\ker S=\dim_{\F_2}\ker S^*=\dim_{\F_2}V_{t',c^{2^{t'}}}.
\]
Finally, since $c\mapsto c^{2^{t'}}$ permutes
$\F_{2^n}^*$, summing the frame counts gives
$M(n,t)=M(n,t')$.
\end{proof}

We recall the three known APN cases from~\cite[Section~VI]{BCC}.
\begin{lemma}\label{lem:allowed}
Let $n\ge3$ be odd. Then $F_t$ is APN over $\F_{2^n}$
for every $t\in\{2,(n+1)/2,n-1\}$.
\end{lemma}

\subsection{Power sums and reciprocal polynomials}

We now turn to some elementary facts from algebraic number
theory that will play a key role in our trace estimates.
The first concerns the minimal polynomial of an algebraic
number whose conjugates have the same absolute value.
The second concerns the Galois invariance of the coefficients
in a weighted power sum. Combining these two facts leads
to a cancellation result for power sums.

The absolute value $2^{w/(2r)}$ considered below arises
from taking $r$th roots of Frobenius eigenvalues.
We use the convention $\gcd(r,0)=r$.
Since our eventual application is to the alternating sum
of cohomological traces, the coefficients in the power sums
are allowed to be negative.

\begin{lemma}\label{lem:circle}
Let $L\subset\mathbb C$ be a number field that is stable
under complex conjugation. Let $\beta$ be a nonzero
algebraic number over $L$, and let
\[
P(X)=\sum_{j=0}^D a_jX^j\in L[X]
\]
be its monic minimal polynomial over $L$.
Suppose that all conjugates of $\beta$ over $L$ have
the same complex absolute value $\rho$. Then
\[
X^D\overline{P}(\rho^2/X)=\overline{a_0}P(X),
\]
where
$\overline{P}(X)=\sum_{j=0}^D\overline{a_j}X^j$.
Suppose further that $L$ is unramified at $2$ and that $\rho=2^{w/(2r)}$
for some positive integer $r$ and some integer $w$.
Then, putting $m=r/\gcd(r,w)$, we have
\begin{equation*}
P(X)\in L[X^m].
\end{equation*}
In particular, this conclusion holds over $\Q$.
\end{lemma}

\begin{proof}
Let $\beta_1,\ldots,\beta_D$ be all the conjugates of
$\beta$ over $L$. Since $P(X)$ is monic, we have
\[
P(X)=\prod_{i=1}^D(X-\beta_i),
\qquad
a_0=(-1)^D\prod_{i=1}^D\beta_i\ne0.
\]
By hypothesis, $|\beta_i|=\rho$ for every $i$, and hence
$\rho^2/\overline{\beta_i}=\beta_i$.
Since $L$ is stable under complex conjugation, we have
$\overline{P}(X)\in L[X]$. Moreover,
\[
\overline{P}(X)=\prod_{i=1}^D(X-\overline{\beta_i}).
\]
It follows that
\begin{equation}\label{eq:reciprocal-circle}
X^D\overline{P}(\rho^2/X)
=\prod_{i=1}^D(\rho^2-\overline{\beta_i}X)=\overline{a_0}\prod_{i=1}^D
\left(X-\frac{\rho^2}{\overline{\beta_i}}\right)
=\overline{a_0}P(X).
\end{equation}
This proves the first assertion.

Comparing the coefficients of $X^{D-j}$ on both sides
of \eqref{eq:reciprocal-circle}, we obtain
\begin{equation*}
\overline{a_j}\rho^{2j}
=\overline{a_0}a_{D-j}
\qquad(0\le j\le D).
\end{equation*}

Now suppose that $L$ is unramified at $2$ and that
$\rho=2^{w/(2r)}$. If $a_j\ne0$, then
\[
2^{wj/r}=\rho^{2j}
=\frac{\overline{a_0}a_{D-j}}{\overline{a_j}}
\in L^\times.
\]
Put $u=2^{wj/r}$, so that $u^r=2^{wj}$.
Let $\mathcal O_L$ be the ring of integers of $L$.
Since $L$ is unramified at $2$, the prime ideal
factorization of $2\mathcal O_L$ takes the form $2\mathcal O_L=\mathfrak p_1\cdots\mathfrak p_g$,
where $\mathfrak p_1,\ldots,\mathfrak p_g$ are distinct
prime ideals of $\mathcal O_L$. 
Choose one of these prime ideals, say $\mathfrak p$,
and denote by
$\operatorname{ord}_{\mathfrak p}:L^\times
\longrightarrow\Z$ the corresponding discrete valuation, defined by the
exponent of $\mathfrak p$ in the prime ideal factorization
of a principal fractional ideal.
By the above factorization, we have $\operatorname{ord}_{\mathfrak p}(2)=1$.
Applying $\operatorname{ord}_{\mathfrak p}$ to the identity
$u^r=2^{wj}$ gives
\[
r\operatorname{ord}_{\mathfrak p}(u)
=wj\operatorname{ord}_{\mathfrak p}(2)
=wj.
\]
Since $\operatorname{ord}_{\mathfrak p}(u)\in\mathbb Z$,
we obtain $r\mid wj$, or equivalently,
$m=\frac{r}{\gcd(r,w)}\mid j$.
Thus every nonzero coefficient of $P(X)$ occurs at an
exponent divisible by $m$. Consequently,
\[
P(X)\in L[X^m].
\]
The assertion over $\Q$ follows because $\Q$ is stable
under complex conjugation and unramified at $2$.
\end{proof}

\begin{lemma}\label{lem:Galois}
Let $L\subset\overline{\Q}$ be a number field, and let
$\beta_1,\ldots,\beta_N$ be distinct nonzero algebraic
numbers with associated coefficients $c_1,\ldots,c_N\in L$.
For each $\beta\in\overline{\Q}^{\times}$, define
\[
c_\beta=
\begin{cases}
c_i,&\text{if }\beta=\beta_i\text{ for some }i,\\
0,&\text{otherwise}.
\end{cases}
\]
Suppose that $\sum_{i=1}^N c_i\beta_i^h\in L$
for every sufficiently large integer $h$. Then
$c_{\sigma(\beta)}=c_\beta$
for every $\beta\in\overline{\Q}^{\times}$ and every
$\sigma\in\Gal(\overline{\Q}/L)$.
In particular, if $c_1,\ldots,c_N\in\mathbb Z$ and
$\sum_{i=1}^N c_i\beta_i^h\in\Q$
for every sufficiently large integer $h$, then
$c_{\sigma(\beta)}=c_\beta$ for every
$\beta\in\overline{\Q}^{\times}$ and every
$\sigma\in\Gal(\overline{\Q}/\Q)$.
\end{lemma}

\begin{proof}
By hypothesis, there exists an integer $h_0$ such that
\[
S_h:=\sum_{i=1}^N c_i\beta_i^h\in L
\qquad(h\ge h_0).
\]
Fix $\sigma\in\Gal(\overline{\Q}/L)$.
Since $\sigma$ fixes every element of $L$, we have
$\sigma(S_h)=S_h$ and $\sigma(c_i)=c_i$ for every $i$.
Consequently,
\[
\sum_{i=1}^N c_i\sigma(\beta_i)^h
=\sum_{i=1}^N c_i\beta_i^h
\qquad(h\ge h_0).
\]

Let $B=\{\beta_1,\ldots,\beta_N\}$ and write
\[
B\cup\sigma(B)=\{\gamma_1,\ldots,\gamma_M\},
\]
where the $\gamma_j$ are distinct. By the definition
of $c_\beta$, we can rewrite the two sums as
\[
\sum_{i=1}^N c_i\sigma(\beta_i)^h
=\sum_{j=1}^M c_{\sigma^{-1}(\gamma_j)}\gamma_j^h,\quad\sum_{i=1}^N c_i\beta_i^h
=\sum_{j=1}^M c_{\gamma_j}\gamma_j^h.
\]
Subtracting the two sums gives
\begin{align*}
\sum_{j=1}^M
\bigl(c_{\sigma^{-1}(\gamma_j)}-c_{\gamma_j}\bigr)
\gamma_j^h=0
\qquad(h\ge h_0).
\end{align*}
Now put
$b_j=c_{\sigma^{-1}(\gamma_j)}-c_{\gamma_j}$ with $1\le j\le M$.
Taking $h=h_0,h_0+1,\ldots,h_0+M-1$, we then get a homogeneous
linear system
\[
\begin{pmatrix}
\gamma_1^{h_0}&\cdots&\gamma_M^{h_0}\\
\gamma_1^{h_0+1}&\cdots&\gamma_M^{h_0+1}\\
\vdots&\ddots&\vdots\\
\gamma_1^{h_0+M-1}&\cdots&\gamma_M^{h_0+M-1}
\end{pmatrix}
\begin{pmatrix}
b_1\\
b_2\\
\vdots\\
b_M
\end{pmatrix}
=0.
\]
Note that the determinant of the coefficient matrix is
\[
\left(\prod_{j=1}^M\gamma_j^{h_0}\right)
\prod_{1\le i<j\le M}(\gamma_j-\gamma_i),
\]
which is nonzero because the $\gamma_j$ are distinct
and nonzero. Hence $b_j=0$ for every $j$, so
$c_{\sigma^{-1}(\beta)}=c_\beta$ for any
$\beta\in B\cup\sigma(B)$. If $\beta\notin B\cup\sigma(B)$, both coefficients are
zero by definition. Thus the equality $c_{\sigma^{-1}(\beta)}=c_\beta$ holds for every
$\beta\in\overline{\Q}^{\times}$.
Replacing $\beta$ by $\sigma(\beta)$ yields $c_{\sigma(\beta)}=c_\beta$,
as desired.

The last assertion follows by taking $L=\Q$.
\end{proof}

The following result shows that the special form of the
minimal polynomials, together with the Galois invariance
of the coefficients, implies the vanishing of certain
weighted power sums.

\begin{corollary}\label{cor:weight-orbits}
Let $L\subset\overline{\Q}$ be a number field and let
$m$ be a positive integer.
Let $\beta_1,\ldots,\beta_N$ be distinct nonzero algebraic
numbers with associated coefficients $c_1,\ldots,c_N\in L$.
Define $c_\beta$ as in Lemma~\ref{lem:Galois}.
Suppose that $c_{\sigma(\beta)}=c_\beta$
for every $\beta\in\overline{\Q}^{\times}$ and every
$\sigma\in\Gal(\overline{\Q}/L)$.
Suppose further that, whenever $c_i\ne0$, the monic
minimal polynomial of $\beta_i$ over $L$ belongs to
$L[X^m]$. Then
\[
\sum_{i=1}^N c_i\beta_i^n=0
\]
for every positive integer $n$ such that $m\nmid n$.
In particular, suppose that $L=\Q$ and that all conjugates
of each $\beta_i$ over $\Q$ have absolute value
$2^{w/(2r)}$, where $r$ is a positive integer and
$w\in\mathbb Z$. Then the power sum vanishes whenever
$\frac{r}{\gcd(r,w)}\nmid n$.
\end{corollary}

\begin{proof}
Let $\zeta$ be a primitive $m$th root of unity and put
$B=\{\beta_i:1\le i\le N,\ c_i\ne0\}$.
For any $\beta\in B$, let $P_\beta(X)$ be its monic
minimal polynomial over $L$. By hypothesis, there exists
$Q_\beta(X)\in L[X]$ such that
\[
P_\beta(X)=Q_\beta(X^m).
\]
For every $0\le j<m$, we have
\[
P_\beta(\zeta^j\beta)
=Q_\beta((\zeta^j\beta)^m)
=Q_\beta(\beta^m)
=P_\beta(\beta)=0.
\]
Thus $\beta,\zeta\beta,\ldots,\zeta^{m-1}\beta$
are $m$ distinct roots of $P_\beta(X)$ and hence are
conjugate to $\beta$ over $L$.
By the Galois invariance of the coefficients, we have
\[
c_\beta=c_{\zeta\beta}=\cdots=c_{\zeta^{m-1}\beta}.
\]
In particular, all these elements belong to $B$.
Consequently, $B$ can be partitioned into disjoint orbits
of the form $\{\beta,\zeta\beta,\ldots,\zeta^{m-1}\beta\}$.

Suppose that $m\nmid n$. Since $\zeta$ is a primitive
$m$th root of unity, we have $\zeta^n\ne1$. Hence the
contribution of each such orbit to the power sum is
\[
\sum_{j=0}^{m-1}c_{\zeta^j\beta}(\zeta^j\beta)^n
=c_\beta\beta^n\sum_{j=0}^{m-1}\zeta^{jn}=c_\beta\beta^n\frac{1-\zeta^{mn}}{1-\zeta^n}=0.
\]
Summing over all these disjoint orbits, we obtain the desired result.

For the last assertion, Lemma~\ref{lem:circle} shows
that the minimal polynomial of each $\beta_i$ over $\Q$
belongs to $\Q[X^m]$, where $m=r/\gcd(r,w)$.
The preceding argument therefore applies.
\end{proof}

For the treatment of noncoprime congruences in
Section~\ref{sec:general-noncoprime}, we need a cancellation
criterion over a number field that is unramified at $2$.
We now combine the preceding results in the following form.

\begin{lemma}\label{lem:unramified-circle}
Let $L\subset\mathbb C$ be a number field that is stable
under complex conjugation and unramified at $2$.
Let $r$ be a positive integer, $w\in\Z$, and put
$\rho=2^{w/(2r)}$ and $m=r/\gcd(r,w)$.
Let $\beta_1,\ldots,\beta_N$ be distinct nonzero algebraic
numbers with associated coefficients $c_1,\ldots,c_N\in L$.
Suppose that all conjugates of each $\beta_i$ over $L$
have absolute value $\rho$.
Then the monic minimal polynomial of each $\beta_i$
over $L$ belongs to $L[X^m]$.

Define $c_\beta$ as in Lemma~\ref{lem:Galois}.
If $c_{\sigma(\beta)}=c_\beta$
for every $\beta\in\overline{\Q}^{\times}$ and every
$\sigma\in\Gal(\overline{\Q}/L)$, then
\[
\sum_{i=1}^N c_i\beta_i^n=0
\qquad\text{whenever }m\nmid n.
\]

In particular, the same conclusion holds if, instead of
assuming the Galois invariance of the coefficients,
we assume that
\[
\sum_{i=1}^N c_i\beta_i^h\in L
\]
for every sufficiently large integer $h$.
\end{lemma}

\begin{proof}
By Lemma~\ref{lem:circle}, the monic minimal polynomial
of each $\beta_i$ over $L$ belongs to $L[X^m]$.
If the coefficients are Galois-invariant over $L$,
Corollary~\ref{cor:weight-orbits} gives
\[
\sum_{i=1}^N c_i\beta_i^n=0
\qquad\text{whenever }m\nmid n.
\]

Finally, if the power sums belong to $L$ for every
sufficiently large integer exponent, then
Lemma~\ref{lem:Galois} guarantees the Galois invariance
of the coefficients. The preceding conclusion therefore
applies.
\end{proof}

\subsection{Frobenius traces}

Fix an odd prime $\ell$ and let $\Q_\ell$ denote the field
of $\ell$-adic numbers. Fix an embedding
$\overline{\Q}\hookrightarrow\overline{\Q}_\ell$ and use it
to regard algebraic cohomological eigenvalues as elements
of $\overline{\Q}\subset\C$.
For a separated scheme $Y$ of finite
type over $\F_2$, write $Y_{\overline{\F}_2}$ for its base
change to the algebraic closure $\overline{\F}_2$.
Throughout, we use the abbreviation
\[
H_c^i(Y)=H_c^i(Y_{\overline{\F}_2},\Q_\ell)
\]
for the $i$th compactly supported \'etale cohomology group
with coefficients in $\Q_\ell$.
Each $H_c^i(Y)$ is a finite-dimensional $\Q_\ell$-vector
space. We define the total compactly supported Betti number
of $Y$ by
\[
\Bc(Y)=\sum_i\dim_{\Q_\ell}H_c^i(Y).
\]
If $Y$ has dimension $r$, then $H_c^i(Y)=0$ for $i>2r$,
so the sum is finite.
The symbol $\Fr_2$ denotes the $2$-power Frobenius endomorphism of
an $\F_2$-model, and on geometric base change it denotes the base
change of that morphism. We use its pullback action on compactly
supported cohomology: on top cohomology of a smooth geometrically connected
$r$-fold its eigenvalue is $2^r$, and an eigenvalue of weight $w$
has complex absolute value $2^{w/2}$. This fixes the Frobenius
convention in every trace and weight formula below.
We write $\#\Fix(f)$ for the number of geometric fixed points of
$f$ whenever its fixed scheme is finite.

\begin{theorem}\label{thm:general}
Let $Y$ be a smooth, geometrically connected, separated scheme
of finite type over $\F_2$, of dimension $r\ge1$.
Let $\pi:Y'\to Y$ be a finite universal homeomorphism over
$\F_2$; the identity map is permitted.
Suppose that $\Theta:Y'\to Y'$ is a finite $\F_2$-endomorphism
with $\Theta^r=\Fr_2$.
Assume that, for some $h_0\ge1$ and every integer $h\ge h_0$,
the fixed scheme is finite and
\begin{equation}\label{eq:full-tail}
\#\Fix(\Theta^h)=
\sum_i(-1)^i\Tr((\Theta^h)^*\mid H_c^i(Y')).
\end{equation}
Put $B=\Bc(Y)$ and $d=\gcd(r,n)$.
For every $n\ge h_0$,
\begin{equation}\label{eq:gcd-error}
\left|\#\Fix(\Theta^n)-2^n\right|
\le (B-1)2^{\,n(1-1/(2d))}.
\end{equation}
In particular, if $\gcd(r,n)=1$, the right side is
$(B-1)2^{n/2}$.
\end{theorem}

\begin{lemma}
\label{lem:compact-pullback}
Let $\pi:Y'\to Y$ be a finite universal homeomorphism of
separated schemes of finite type over $\F_2$.
Proper pullback gives Frobenius-equivariant isomorphisms
\[
\pi^*:H_c^i(Y)\xrightarrow{\ \sim\ }H_c^i(Y')
\qquad\text{for every }i.
\]
If $Z$ is a geometrically integral separated scheme of finite
type over $\F_2$, of dimension $r$, and $f:Z\to Z$ is finite
and dominant, then $H_c^{2r}(Z)$ is one-dimensional and $f^*$
acts on it by the generic degree $\deg(f)$.
For a nonreduced scheme, this assertion applies to its reduction.
\end{lemma}
\begin{proof}
Topological invariance of the \'etale site gives
$\Q_\ell\simeq R\pi_*\Q_\ell$ via the adjunction unit
\cite{Stacks}.
Since $\pi$ is finite, it is proper and $R\pi_!=R\pi_*$.
Applying compactly supported cohomology therefore gives the
displayed isomorphism, with the usual proper pullback as its map.
The isomorphism commutes with Frobenius because $\pi$ is defined
over $\F_2$.

For the degree assertion, work over $\overline{\F}_2$ and choose
a dense smooth open $V\subset Z$ such that $f^{-1}(V)$ is smooth
and $f^{-1}(V)\to V$ is finite flat of degree $\deg(f)$.
Such a $V$ exists by generic flatness after removing the image
of the nonsmooth locus.
The complements have dimension at most $r-1$, so extension by
zero identifies the top compactly supported cohomology of each
open with that of $Z$.
On a smooth connected $r$-fold the class of a closed point has
trace one. Finite flat pullback replaces that class by the
scheme-theoretic fiber, whose total length is $\deg(f)$.
Compatibility of these classes with pullback gives the asserted
scalar; this is the top-degree formula in
\cite[Theorem~24.1 and Remark~24.2(f)]{MilneEC}.
Passing to the reduction preserves \'etale cohomology and proper
pullback by the first part.
\end{proof}

\begin{lemma}
\label{lem:full-tail-trace}
Let $U$ be a reduced affine scheme of finite type over $\F_2$.
Suppose that commuting $\F_2$-morphisms $\tau,\Theta:U\to U$
satisfy
\[
\tau^d=\mathrm{id},\qquad
\Theta^m=\tau^a\Fr_2,
\]
where $d,m\ge1$ and $a\in\mathbb Z$.
Then $\tau$ is an automorphism and $\Theta$ is finite and
radicial. For every $j\in\mathbb Z$ and every integer $h\ge m$,
the fixed scheme is finite and reduced, and
\begin{equation}\label{eq:abstract-joint-tail}
\#\Fix(\tau^j\Theta^h)
=\sum_i(-1)^i
\Tr((\tau^j\Theta^h)^*\mid H_c^i(U)).
\end{equation}
The action on the right is proper pullback with constant
coefficients.
\end{lemma}
\begin{proof}
The relation $\tau^d=\mathrm{id}$ gives the inverse of $\tau$,
and commutativity gives $\Theta^{md}=\Fr_2^d$.
On the affine coordinate algebra $A$, the image of
$(\Theta^*)^{md}$ is $A^{2^d}$.
The algebra $A$ is finite over $A^{2^d}$, hence finite over
$\Theta^*A$; this proves finiteness of $\Theta$.
Its geometric fibers have at most one point because the same
is true of its iterate $\Fr_2^d$, so $\Theta$ is radicial.
It is also surjective, since its iterate is surjective.
For every $j\in\mathbb Z$ and $h\ge1$, commutativity gives
\[
(\tau^j\Theta^h)^{md}=\Fr_2^{dh}.
\]
Thus $\Fix(\tau^j\Theta^h)$ is a closed subscheme of the finite
reduced scheme $\Fix(\Fr_2^{dh})$, a disjoint union of geometric
points. It is therefore finite and reduced.

Choose a closed immersion $U\hookrightarrow\mathbb A^N$ over
$\F_2$ and take the closure $X$ of the joint orbit graph
\[
y\longmapsto(\tau^j\Theta^i y)_{
0\le j<d,\ 0\le i<m}
\]
in $(\mathbb P^N)^{dm}$.
The graph is closed in $(\mathbb A^N)^{dm}$ and its
$(0,0)$-coordinate identifies it with $U$.
Cyclic shift of the $j$-coordinate extends $\tau$ to $X$.
Shift of the $i$-coordinate extends $\Theta$: at $i=m-1$ the
new coordinate is Frobenius of the $(j+a,0)$-coordinate, with
$j+a$ read modulo $d$.
Both ambient maps preserve the closure and have the affine
product as its own inverse image.
Thus $\iota:U\hookrightarrow X$ is a compactification on which
both maps extend, and its reduced boundary $Z=X\setminus U$
is totally invariant.

Base change this compactification to $\overline{\F}_2$, keeping
the notation $U,X,\tau,\Theta$ and their specified $\F_2$-models.
Write $h=qm+i$ with $q\ge1$ and $0\le i<m$, and set
$f=\tau^{j+aq}\Theta^i$ on $X$.
Then $g:=\Fr_2^qf$ restricts to $\tau^j\Theta^h$ on $U$.
Use the correspondence $c=(f,\mathrm{id}):X\to X\times X$
and its $q$th Frobenius twist $c^{(q)}=(g,\mathrm{id})$.
Set $\mathcal F=\iota_!\Q_\ell$.
Since $g^{-1}(U)=U$, pullback of extension by zero gives the
canonical identification
\[
u_q:g^*\mathcal F\xrightarrow{\ \sim\ }\mathcal F,
\]
induced by the identity on the constant sheaf over $U$.
This is a cohomological correspondence because the second
projection is the identity.
By \cite[Section~1.1.7(a)]{Varshavsky}, its action is the
composition of proper pullback by $g$ with $u_q$.
Under $H^i(X,\mathcal F)=H_c^i(U)$, this is exactly
$(\tau^j\Theta^h)^*$.

The schemes $X$ and the source of $c$ are proper, the first
projection is proper, the second projection $c_2$ is the identity,
and $Z$ is invariant. Both ramification quantities for the
identity second projection satisfy
\[
\max\{\operatorname{ram}(c_2|_U),\operatorname{ram}(c_2,Z)\}
\le1.
\]
Since $q\ge1$, we have $2^q>1$, so the threshold in
\cite[Theorem~2.3.2(c)]{Varshavsky} is met for every $j$
and every $h\ge m$ under consideration.
In ideal terms, invariance and the Frobenius factor give
\[
g^*\mathcal I_Z\cdot\mathcal O_X
\subset\mathcal I_Z^{\,2^q}
\subset\mathcal I_Z^2,
\]
so the twisted correspondence contracts the boundary.
The local stalk map at each fixed point in $U$ is the identity
of $\Q_\ell$, with trace one. The theorem therefore gives
\eqref{eq:abstract-joint-tail}.

\end{proof}

Deligne's theorem assigns every Frobenius eigenvalue on
$H_c^i$ of the constant sheaf an integer weight $0\le w\le i$,
shared by all its complex conjugates
\cite[Corollary~3.3.4]{Deligne}.
This is the common-modulus hypothesis in
Lemmas~\ref{lem:circle} and~\ref{lem:unramified-circle}.

\begin{proof}[Proof of Theorem~\ref{thm:general}]
\emph{The top term.}
Lemma~\ref{lem:compact-pullback} identifies the compactly
supported cohomology of $Y'$ and $Y$, with their Frobenius actions.
We may pass to the reduction of $Y'$, which is geometrically
integral. The map $\Theta$ is surjective because its $r$th
iterate is Frobenius. Thus $\Theta^r=\Fr_2$ gives
$\deg(\Theta)^r=2^r$, so $\deg(\Theta)=2$.
The same lemma therefore gives the top eigenvalue $2$.
Its multiplicity is one because $Y$ is geometrically connected.

\smallskip\noindent
\emph{Galois invariance.}
Every eigenvalue $\beta$ of $\Theta^*$ is algebraic, since
$\beta^r=\alpha$ is an algebraic Frobenius eigenvalue.
If $\alpha$ has weight $w$, every conjugate of $\beta$ has modulus
$2^{w/(2r)}$.
By the integer identities \eqref{eq:full-tail} and
Lemma~\ref{lem:Galois}, the signed multiplicities of the
$\Theta^*$-eigenvalues in the alternating trace are
Galois-invariant. The weight-$w$ part is separately stable,
since all conjugates of $\alpha$ have the same weight.

\smallskip\noindent
\emph{The surviving weights.}
By Corollary~\ref{cor:weight-orbits}, the contribution of weight
$w$ to the $n$th trace is zero unless
\[
\frac r{\gcd(r,w)}\mid n
\quad\Longleftrightarrow\quad r\mid wn
\quad\Longleftrightarrow\quad \frac r d\mid w.
\]
The top group has dimension one and eigenvalue $2$.
All other Frobenius eigenvalues have weight at most $2r-1$:
the lower cohomology groups have the usual weight bound, and
$H_c^{2r}(Y')$ is pure of weight $2r$.
The largest possible surviving non-top weight is therefore
$2r-r/d$.
Each corresponding $\Theta$ eigenvalue has modulus at most
$2^{1-1/(2d)}$.
Apply the triangle inequality to the surviving terms, counting
actual cohomological dimensions by at most $B-1$.
\end{proof}

When $\gcd(r,n)=1$, only weights divisible by $r$ can contribute.
Among the weights $0,\ldots,2r$ of the constant sheaf, these are
$0,r,2r$. The cancellation takes place in the alternating trace.

To illustrate the improvement provided by
Theorem~\ref{thm:general}, consider the case $r=2$.
In their study of equations in Suzuki groups,
Bandman et al.~\cite[Theorem~3.6]{BGGKPP} considered a
smooth geometrically connected affine surface $U$ with
an endomorphism $\alpha$ satisfying $\alpha^2=\Fr_2$.
For odd $n>1$, they obtained the estimate
\[
\left|\#\Fix(\alpha^n)-2^n\right|
\le b_1(U)2^{3n/4}+b_2(U)2^{n/2},
\]
where $b_i(U)$ denotes the ordinary $\ell$-adic Betti number.

Applying Lemma~\ref{lem:full-tail-trace} and
Theorem~\ref{thm:general} to this surface, and using
Poincar\'e duality and the vanishing of ordinary cohomology
above degree two, we obtain
\[
\left|\#\Fix(\alpha^n)-2^n\right|
\le \bigl(b_1(U)+b_2(U)\bigr)2^{n/2}.
\]
The improvement comes from the cancellation of the
weight-three contribution in the alternating trace.

A product of curves illustrates the exponent in
\eqref{eq:gcd-error}. Let $C/\F_2$ be a smooth geometrically
connected curve, and define on $C^r$
\[
\Theta(x_1,\ldots,x_r)=(\Fr_2x_r,x_1,\ldots,x_{r-1}).
\]
Then $\Theta^r=\Fr_2$. If $d=\gcd(r,n)$, the permutation
underlying $\Theta^n$ has $d$ cycles, and
\[
\#\Fix(\Theta^n)=\#C(\F_{2^{n/d}})^d
=2^n+O_{C,r}\bigl(2^{n(1-1/(2d))}\bigr).
\]
Thus $r\mid n$ gives the usual $r$-dimensional Weil exponent,
whereas $\gcd(r,n)=1$ gives the curve exponent.

\section{Covers for signed congruences}\label{sec:covers}

We construct covers whose fixed points count the frames in
\eqref{eq:frame-count}. The two constructions correspond to the
two signs in the following criterion. We prove geometric
connectedness, construct the Frobenius root, identify its fixed
points, and then bound the compact Betti number.

\begin{theorem}\label{thm:signed}
Suppose $n>r$, $2\le t<n$, and $\gcd(r,s)=1$.
In either of the following cases,
\[
\begin{array}{lll}
\text{negative:}&r\ge2,\ s\ge1,&rt\equiv-s\pmod n,\\
\text{positive:}&r\ge3,\ 1\le s<r,&rt\equiv s\pmod n,
\end{array}
\]
we have $M(n,t)>0$, and hence $F_t$ is not APN, whenever
\begin{equation}\label{eq:linear-cost}
n>24r+18s+22.
\end{equation}
Sharper explicit Betti bounds are given in
Sections~\ref{sec:negative} and \ref{sec:positive}.
\end{theorem}

\subsection{Negative congruences}
\label{sec:negative}

Put
\[
f_u(X)=\frac{X^2+X}{u},\qquad
F_{\boldsymbol u}=f_{u_{r-1}}\circ\cdots\circ f_{u_0}.
\]
Let $Y^-_{r,s}$ parametrize pairs consisting of a parameter tuple
$\boldsymbol u\in(\mathbb G_m)^r$ and an ordered
$\F_2$-independent triple of roots of
\begin{equation}\label{eq:negative-cover}
F_{\boldsymbol u}(X)^{2^s}+X.
\end{equation}
For $r\ge2$ and $s\ge1$, this linearized polynomial has degree
$2^{r+s}$, an invertible leading coefficient, and derivative one.
Its roots form a finite \'etale local system of binary dimension
$r+s$ on the parameter torus. The independent triples form a
finite \'etale cover, so $Y^-_{r,s}$ is smooth affine of pure
dimension $r$. Since $F_{\boldsymbol u}(1)=0$, its root space
does not contain $1$.

The geometric root group is the Galois group of the splitting field
over $\overline{\F}_2(u_0,\ldots,u_{r-1})$, acting on the binary
root space. Theorem~\ref{thm:app-monodromy} identifies it with
$\GL_{r+s}(2)$. Its transitive action on frames shows that
$Y^-_{r,s}$ is geometrically connected. The proof first treats a
coefficient family, then passes to the parameters $u_i$ through
a flag cover.

To apply Theorem~\ref{thm:general}, we need a regular Frobenius
root and a trace formula for all sufficiently large powers.
Write
$G_{\boldsymbol u}=f_{u_{r-2}}\circ\cdots\circ f_{u_0}$.
The regular map
\begin{equation*}
\Phi_s(\boldsymbol u;z_j)=
(u_{r-1}^{2^s},u_0,\ldots,u_{r-2};
G_{\boldsymbol u}(z_j)^{2^s})
\end{equation*}
satisfies $\Phi_s^r=\Fr_2^s$.
This is seen from the chain
$z_{j,i+1}=f_{u_i}(z_{j,i})$ with
$z_{j,r}^{2^s}=z_{j,0}$.
If $G_{\boldsymbol u}(z)^{2^s}=0$ for a root $z$, then
$F_{\boldsymbol u}(z)=0$, and \eqref{eq:negative-cover} gives $z=0$.
Thus the root map is injective and preserves frames.

For the Frobenius-root construction, assume $\gcd(r,s)=1$.
Section~\ref{sec:general-noncoprime} treats the noncoprime case.
Choose $a,b\ge0$ with $sa-rb=1$ and $1\le a<r$.
On the perfection set $\Theta=\Phi_s^a\Fr_2^{-b}$.
Then $\Theta^r=\Fr_2$ and $\Theta^s=\Phi_s$.
For the original coordinate algebra $A$, set
\begin{equation}\label{eq:finite-regularization}
A'=\F_2[\Theta^{i*}A:0\le i<r].
\end{equation}
Each generator is integral over $A$, because
\[
(\Theta^{i*}x)^{2^{bi}}=(\Phi_s^*)^{ai}x\in A.
\]
A finite generating set of $A$ gives a finite generating set
of each $\Theta^{i*}A$, so these integrality relations make
$A'$ finite over $A$.
Since $A'$ lies in the perfection of $A$, the resulting map
$\pi:Y'=\operatorname{Spec}A'\to Y^-_{r,s}$ is a finite
universal homeomorphism over $\F_2$.
Its pullback induces a Frobenius-equivariant isomorphism on
compactly supported cohomology by Lemma~\ref{lem:compact-pullback}.
The algebra is $\Theta$-stable because
$\Theta^{r*}A=\Fr_2^*A\subset A$.
Thus $\Theta$ is a regular $\F_2$-endomorphism of $Y'$.

Apply Lemma~\ref{lem:full-tail-trace} with $m=r$, $d=1$,
$a=0$, and $\tau=\mathrm{id}$.
It makes $\Theta$ finite and radicial and gives
\eqref{eq:full-tail} for every $h\ge r$.
Moreover $\deg(\Theta)^r=\deg(\Fr_2)=2^r$, so
$\deg(\Theta)=2$.
Lemma~\ref{lem:compact-pullback} gives its top eigenvalue $2$.

The fixed-point identity is
\begin{equation}\label{eq:frame-dictionary}
\#\Fix(\Theta^n)
=\sum_{c\ne0}(2^{k_c}-1)(2^{k_c}-2)(2^{k_c}-4)
\quad\text{if }rt\equiv-s\pmod n.
\end{equation}
On points over a perfect field, the inverse rotation is
\[
\Psi(\boldsymbol u;z_j)
=(u_1,\ldots,u_{r-1},u_0^{2^{-s}};f_{u_0}(z_j)),
\qquad \Psi=\Phi_s^{-1}=\Theta^{-s}.
\]
A $\Theta^n$-fixed point is $\Fr_2^n$-fixed, hence is defined over
$K$. On its finite orbit, the congruence gives
$\Psi=\Theta^{-s}=\Theta^{rt}=\Fr_2^t$.
The parameter and root coordinates are therefore exactly
$u_i=c^{2^{it}}$ and $z_j^2+z_j=c z_j^{2^t}$.

Conversely, these data over $K$ give
$F_{\boldsymbol u}(z_j)=z_j^{2^{rt}}$ by successive composition.
The congruence $rt\equiv-s$ makes the negative closing equation
hold, including the wraparound parameter in $\Psi$.
They thus define a point $P$ of the frame cover with
$\Psi P=\Fr_2^tP$ and $\Phi_sP=\Fr_2^{-t}P$.
Its unique lift through the universal homeomorphism is again
$K$-rational. The expression
$\Theta=\Phi_s^a\Fr_2^{-b}$ yields
$\Theta P=\Fr_2^{-at-b}P$, so $\Theta^nP=P$.
Finally, counting ordered independent triples in each binary kernel
gives \eqref{eq:frame-dictionary}.

We use two affine presentations to bound the total compact Betti
number. They give
\begin{align}
C_{r,s}&=\binom{4r+3s+3}{r}4^{\,4r+3s+4},\notag
\\
E^-_{r,s}&=\binom{r+3}{3}
\bigl(\max(2^{r+s},r+8)+1\bigr)^{r+4},\notag
\\
\Bc(Y^-_{r,s})&\le B^-_{r,s}:=\min(C_{r,s},E^-_{r,s}),\notag\\
\log_2(B^-_{r,s}-1)&<12r+9s+11.\label{eq:logB}
\end{align}

For the cubic presentation, use the chain construction in
Section~\ref{subsec:positive-ci}, with the Frobenius chain directed
from $z_{j,r}$ to $z_{j,0}$, so that
$z_{j,r}^{2^s}=z_{j,0}$. Write
$\Delta_i=\operatorname{Moore}_3(z_{1,i},z_{2,i},z_{3,i})$.
The frame condition makes $\Delta_0$ a unit, and the closing
relation gives $\Delta_r^{2^s}=\Delta_0$, so $\Delta_r$ is a
unit as well. The determinant identity along the chain then
forces every inverse parameter to be a unit. Thus the presentation
defines the original cover. It has $4r+3s+4$ variables and
$3r+3s+4$ equations of degree
at most three. Its dimension is $r$, so the affine
complete-intersection bound in \cite[Theorem~1.2.1]{WZ} gives
$C_{r,s}$.

For a presentation with fewer variables, define
\[
A_0(X)=X,\quad D_0=1,\qquad
A_{i+1}=A_i^2+D_iA_i,\quad D_{i+1}=D_i^2u_i.
\]
Then $F_{\boldsymbol u}=A_r/D_r$. Counting both the parameter
variables and $X$, the total degrees are
$\deg A_r=2^r$ and $\deg D_r=2^r-1$.
Use the $r$ parameters, three roots, and one further variable $w$.
Impose the three equations
\[
A_r(z_j)^{2^s}+D_r^{2^s}z_j=0\qquad(1\le j\le3)
\]
and the inverse equation
\[
w\Bigl(\prod_i u_i\Bigr)
\operatorname{Moore}_3(z_1,z_2,z_3)=1.
\]
Here $\operatorname{Moore}_3$ is the determinant of the matrix
$(z_j^{2^{i-1}})_{1\le i,j\le3}$. Over $\F_2$ it is the product
of the seven nonzero binary linear combinations of the $z_j$,
and has degree seven.

The root equations have total degree at most $2^{r+s}$, and the
inverse equation has degree $r+8$. The latter makes every $u_i$
and the Moore determinant invertible. Clearing the denominators
is therefore reversible in the coordinate ring, and the resulting
scheme is isomorphic to $Y^-_{r,s}$. It is a smooth complete
intersection with $r+4$ variables and four equations. Applying
the same Betti bound gives $E^-_{r,s}$.
Finally,
$\binom{4r+3s+3}{r}\le2^{4r+3s+3}$ gives
$C_{r,s}\le2^{12r+9s+11}$, and hence \eqref{eq:logB}.

\begin{proposition}\label{prop:negative}
Let $2\le t<n$, $r\ge2$, $s\ge1$, $\gcd(r,s)=1$, and $n>r$.
If $rt\equiv-s\pmod n$, then $M(n,t)>0$, and hence $F_t$
is not APN, whenever
\[
2^n>(B^-_{r,s}-1)^2.
\]
In particular, \eqref{eq:linear-cost} suffices.
\end{proposition}
\begin{proof}
The congruence implies $\gcd(r,n)=1$.
Theorem~\ref{thm:general} gives a square-root error.
The displayed condition makes the fixed-point count positive.
By \eqref{eq:frame-dictionary}, this is $M(n,t)$, so
Lemma~\ref{lem:bridge} excludes the APN property.
Finally apply \eqref{eq:logB}.
\end{proof}

\subsection{Positive congruences}
\label{sec:positive}

Assume $r\ge3$, $1\le s<r$, and $\gcd(r,s)=1$.
Let $Y^+_{r,s}$ parametrize the ordered $\F_2$-independent
triples of roots of
\begin{equation*}
Q_{\boldsymbol u}(X)=F_{\boldsymbol u}(X)+X^{2^s},
\qquad \boldsymbol u\in(\mathbb G_m)^r.
\end{equation*}
The polynomial has degree $2^r$ and invertible leading and linear
coefficients. Its root space has binary dimension $r$, and
$Q_{\boldsymbol u}(1)=1$. As for the negative cover, the independent
triples form a finite \'etale cover of the parameter torus.
Thus $Y^+_{r,s}$ is smooth affine of dimension $r$.
The condition $r\ge3$ ensures that its geometric fibers contain
independent triples.

\subsubsection{An exact graph model and geometric connectedness}

Let $q=2^m\ge8$, and let $D$ be the set of points of
$\mathbb P^2(\F_q)$ outside the seven lines defined over $\F_2$.
Write $P(v)=v^{[2]}$ for coordinatewise Frobenius.
Define a directed edge $v\to w$ by
\[
w\in\langle v,v^{[2]}\rangle,\qquad
w\ne v,v^{[2]},\qquad v,w\in D.
\]
Let $A$ be the adjacency matrix, with rows indexed by sources and
columns by targets. We also write $P$ for the permutation matrix
whose entry $P(v,w)$ is one exactly when $w=P(v)$.

The map
\[
v\longmapsto L(v):=\langle v,v^{[2]}\rangle
\]
is a bijection from $D$ to the lines containing no $\F_2$-point.
To prove this, note first that membership in $D$ is equivalent to
the independence of the three coordinates over $\F_2$.
The Moore determinant is therefore nonzero, so
$v,v^{[2]},v^{[4]}$ are independent. If an $\F_2$-point lay on
$L(v)$, it would also lie on $L(v)^{[2]}$. Their intersection is
$\langle v^{[2]}\rangle$, which contains no $\F_2$-point.

Conversely, let $\ell$ contain no $\F_2$-point. The lines
$\ell$ and $\ell^{[1/2]}$ are distinct, since a line fixed by
Frobenius is defined over $\F_2$. Put
$v=\ell\cap\ell^{[1/2]}$. Then $v,v^{[2]}\in\ell$, and these
points are distinct because $\ell$ contains no $\F_2$-point.
If $v$ lay on an $\F_2$-line, that line would also contain
$v^{[2]}$ and would equal $\ell$, a contradiction. Thus $v\in D$
and $L(v)=\ell$. This also proves uniqueness of the inverse.

Each such line meets the seven $\F_2$-lines at seven distinct
points, so it contains $q-6$ points of $D$. Dually, each point of
$D$ lies on $q-6$ lines containing no $\F_2$-point. Removing the
two incidences represented by $I$ and $P$ shows that every row
and column of $A$ has sum $q-8$.
Every point of $D$ has a unique representative $(1,x,y)$, where
$x\notin\{0,1\}$ and $y\notin\{0,1,x,x+1\}$. Hence
$|D|=(q-2)(q-4)$.

\begin{lemma}\label{lem:positive-graph}
For every $q=2^m\ge8$,
\begin{align}
\#Y^+_{r,s}(\F_q)&=\Tr(A^rP^{-s}),\label{eq:positive-graph}\\
\left|\#Y^+_{r,s}(\F_q)-(q-8)^r\right|
&\le\bigl((q-2)(q-4)-1\bigr)(\sqrt q+2)^r.\label{eq:positive-graph-bound}
\end{align}
\end{lemma}
\begin{proof}
With the stated matrix convention, the trace counts paths
$v_0\to\cdots\to v_r=P^sv_0$.
We show that each path determines one point of the frame cover.
Normalize every projective representative to have first coordinate
one. For an edge $v\to w$, there are unique scalars $a,b$ with
\[
w=av+bv^{[2]},\qquad a+b=1,\qquad ab\ne0.
\]
If $z=\lambda v$ and $z^{[2]}+z=\mu w$, comparison of the
coefficients of the independent vectors $v,v^{[2]}$ gives
\[
\lambda=\mu a,\qquad \lambda^2=\mu b,
\qquad\text{and therefore}\qquad \lambda=b/a.
\]
Thus the edge determines its source vector $z$ uniquely.
Apply this to the $r$ edges to obtain
$\boldsymbol z_0,\ldots,\boldsymbol z_{r-1}$, and set
$\boldsymbol z_r=\boldsymbol z_0^{[2^s]}$.
The direction of each $\boldsymbol z_i^{[2]}+\boldsymbol z_i$
is $v_{i+1}$, so there is a unique $u_i\ne0$ such that
\[
\boldsymbol z_i^{[2]}+\boldsymbol z_i=u_i\boldsymbol z_{i+1}.
\]
Writing $\boldsymbol z_i=(z_{1,i},z_{2,i},z_{3,i})$, composition
gives $F_{\boldsymbol u}(z_{j,0})=z_{j,0}^{2^s}$ for each $j$.
The initial triple is independent because $v_0\in D$.
This constructs a point of $Y^+_{r,s}(\F_q)$ with no scalar
choice remaining.

Conversely, start from a point of the frame cover and form its
root chains. A binary dependence at an intermediate step would
propagate to the last step, contradicting the independence of
$\boldsymbol z_r=\boldsymbol z_0^{[2^s]}$.
Every intermediate direction therefore lies in $D$.
The relation $\boldsymbol z_i^{[2]}+\boldsymbol z_i
=u_i\boldsymbol z_{i+1}$ puts consecutive directions on the
required line. The target cannot equal either excluded direction:
that would make $\boldsymbol z_i$ proportional to
$\boldsymbol z_i^{[2]}$, contrary to its nonzero Moore determinant.
The resulting path closes at $P^sv_0$. These constructions are
inverse, proving \eqref{eq:positive-graph}.

For the estimate, put $T=A+I+P$.
Let $J$ be the incidence matrix of $\mathbb P^2(\F_q)$,
with rows indexed by lines and columns by points. It satisfies
\[
J^*J=qI+\boldsymbol1\boldsymbol1^*.
\]
Extend a zero-sum function on $D$ by zero to all plane points.
The displayed identity shows that applying $J$ multiplies its
norm by $\sqrt q$. Restrict to the lines containing no
$\F_2$-point and relabel these lines by the bijection $v\mapsto L(v)$.
This operation gives $T$, so its norm on the zero-sum subspace
is at most $\sqrt q$.

The constant row and column sums show that both the constant
line and its orthogonal complement are invariant under $A$.
They are also invariant under the permutation matrix $P$.
Since $P$ is unitary, $\|A\|\le\sqrt q+2$ on that complement.
The constant line contributes $(q-8)^r$ to
$\Tr(A^rP^{-s})$. The complement has dimension
$(q-2)(q-4)-1$, and the absolute value of its trace is at most
this dimension times $(\sqrt q+2)^r$.
This proves \eqref{eq:positive-graph-bound}.
\end{proof}

For $r\ge5$, the error in \eqref{eq:positive-graph-bound} is
$O(q^{2+r/2})=o(q^r)$.
All geometric components are defined over a common finite extension.
Along extensions containing that field, the usual trace formula
and weight bounds give one leading term $q^r$ for each component,
with error $O(q^{r-1/2})$ \cite{Deligne}.
Comparison with \eqref{eq:positive-graph-bound} forces the number
of components to be one. Since the cover is smooth, it is
geometrically integral. This proves connectedness for all $r\ge5$
without a coprimality assumption on $r,s$.

For $r=3,4$, we instead determine the geometric root group.
Work over an algebraically closed field $k$ of characteristic two.
Let $M$ be a generic monic linearized polynomial of degree $2^r$
whose linear coefficient and value $M(1)$ are nonzero.
Its generic root group is $\GL_r(2)$.
Indeed, form the subspace polynomial of algebraically independent
elements $z_1,\ldots,z_r$, and let $K_0$ be the field generated over
$k$ by its coefficients. Each $z_i$ is algebraic over $K_0$, so
$K_0$ has transcendence degree $r$. The $r$ coefficients are
therefore algebraically independent.
Every invertible binary change of the $z_i$ fixes the coefficients,
and every splitting-field automorphism acts invertibly on their
binary span. These two inclusions identify the group with
$\GL_r(2)$.

Put $P_0=M/M(1)+X^{2^s}$.
This polynomial is separable, has degree $2^r$, and vanishes at $1$.
The change of coefficient spaces is invertible: if $c_r$ is the
leading coefficient of $P_0$, then
$M=(P_0+X^{2^s})/c_r$ and $M(1)=1/c_r$.
Factorizations $P_0=F_{\boldsymbol u}$ correspond to complete
flags in $\ker P_0$ beginning with $\langle1\rangle$.
At each step, if $w$ is the image of a representative of the next
flag step, the parameter is $w^2+w$. Changing the representative
changes $w$ by zero or one, so the parameter is well defined and
nonzero. The final parameter is fixed by the leading coefficient.
The successive kernels recover the flag. These constructions are
regular after an \'etale splitting base change and descend, giving
a finite \'etale cover by the parameter torus of degree
\[
d_r=\prod_{i=2}^{r-1}(2^i-1).
\]

Let $K$ be the coefficient function field of $M$, let $L/K$ be
its splitting field, and let $E/K$ be the function-field extension
of this flag cover, all in a common algebraic closure of $K$.
Then $G=\Gal(L/K)=\GL_r(2)$ and $[E:K]=d_r$.
After the parameter extension the root group is
$H=\Gal(LE/E)$, viewed as a subgroup of $G$ by restriction, and
\[
[G:H]=[L\cap E:K]\mid[E:K]=d_r.
\]
Thus $H$ contains a Sylow $2$-subgroup of $G$.
By Lemma~\ref{lem:app-overgroup}, a proper $H$ would be contained
in a proper parabolic subgroup.
For $r=3$, every proper parabolic index is divisible by $7$,
whereas $d_3=3$; for $r=4$, every such index is divisible by $5$,
whereas $d_4=21$. Both possibilities contradict the displayed
divisibility. Hence $H=G$ for $r=3,4$.
Transitivity on ordered independent triples proves geometric
connectedness in these two ranks.

\subsubsection{A regular shift and the positive fixed-point identity}

Define
\begin{equation*}
\Phi_s(\boldsymbol u;z_j)=
(u_1,\ldots,u_{r-1},u_0^{2^s};f_{u_0}(z_j)).
\end{equation*}
For the new parameters $\boldsymbol u'$,
\[
F_{\boldsymbol u'}(f_{u_0}(z))
=f_{u_0^{2^s}}(F_{\boldsymbol u}(z))
=f_{u_0^{2^s}}(z^{2^s})
=f_{u_0}(z)^{2^s}.
\]
Since $Q_{\boldsymbol u}(1)=1$, the root space meets
$\ker f_{u_0}=\{0,1\}$ only at zero. Thus the root map is injective.
After $r$ shifts, every parameter is raised to $2^s$ and the root
becomes $F_{\boldsymbol u}(z)=z^{2^s}$.
Consequently $\Phi_s^r=\Fr_2^s$.
The finite regularization \eqref{eq:finite-regularization}
therefore gives a model with $\Theta^r=\Fr_2$.
Lemma~\ref{lem:full-tail-trace}, with $m=r$ and $\tau=\mathrm{id}$,
gives the exact trace for every $h\ge r$.
Its generic degree is $2$, so
Lemma~\ref{lem:compact-pullback} gives the top eigenvalue $2$.

Suppose $rt\equiv s\pmod n$.
A $\Theta^n$-fixed point is $\Fr_2^n$-fixed and satisfies
$\Phi_sP=\Fr_2^tP$.
The parameter equations give $u_i=c^{2^{it}}$, and the root equation
is $z^2+z=c z^{2^t}$.
Conversely, these data give
$F_{\boldsymbol u}(z)=z^{2^{rt}}=z^{2^s}$ and
$\Phi_sP=\Fr_2^tP$.
For $sa-rb=1$ and $\Theta=\Phi_s^a\Fr_2^{-b}$,
we obtain $\Theta P=\Fr_2^{at-b}P$ over the finite field,
hence $\Theta^nP=P$.
The universal homeomorphism has a unique lift over a perfect field.
Thus the positive cover satisfies the identity
\eqref{eq:frame-dictionary}, with $rt\equiv s$ in place of $-s$.

\subsubsection{Explicit complete-intersection bounds}
\label{subsec:positive-ci}

To keep the defining degrees small, introduce coordinates for
each step of the composition and each Frobenius step.
Use $r$ variables $v_i$, the $3(r+1)$ chain coordinates $z_{j,i}$,
$3(s-1)$ intermediate Frobenius coordinates, and four inverse
variables for the frame condition. Impose
\[
z_{j,i+1}=v_i(z_{j,i}^2+z_{j,i})
\qquad(1\le j\le3,\ 0\le i<r).
\]
For each $j$, a chain of $s$ quadratic equations joins
$z_{j,0}$ to $z_{j,r}$ by successive squaring, so that
$z_{j,r}=z_{j,0}^{2^s}$.
Writing $z_j=z_{j,0}$, impose the four frame equations
\[
w_1z_1=1,\quad w_2z_2(z_1+z_2)=1,\quad
w_3z_3(z_1+z_3)=1,\quad
w_4(z_2+z_3)(z_1+z_2+z_3)=1.
\]
Their product inverts the seven-factor Moore determinant.

These equations also force every $v_i$ to be invertible.
To see this, set
\[
z_{\epsilon,i}=\sum_{j=1}^3\epsilon_jz_{j,i},\qquad
\Delta_i=\prod_{\epsilon\in\F_2^3\setminus\{0\}}z_{\epsilon,i}.
\]
The closing equations give $\Delta_r=\Delta_0^{2^s}$, so
$\Delta_r$ is a unit. The composition equations give
\[
\Delta_{i+1}
=v_i^7\Delta_i\prod_{\epsilon\in\F_2^3\setminus\{0\}}
(z_{\epsilon,i}+1).
\]
If $\Delta_{i+1}$ is a unit, every factor on the right is a unit.
Induction backwards from $i=r-1$ therefore proves that every
$v_i$ is a unit in the coordinate ring. Setting $u_i=v_i^{-1}$
recovers the original cover, and all intermediate and inverse
coordinates are uniquely determined. This proves an isomorphism
of schemes.

There are
\[
N=r+3(r+1)+3(s-1)+4=4r+3s+4
\]
variables and $3r+3s+4=N-r$ equations, all of degree at most three.
The scheme is smooth of dimension $r$, so this is a complete
intersection. The bound in \cite[Theorem~1.2.1]{WZ} gives
\[
\Bc(Y^+_{r,s})\le\binom{N-1}{r}4^N=C_{r,s},
\qquad C_{r,s}-1<2^{12r+9s+11}.
\]

A presentation with fewer variables uses the three roots, the
$r$ parameters, and one inverse variable.
For the successive numerators and denominators, take
$A_0(X)=X$, $D_0=1$, and
\[
D_{i+1}=u_iD_i^2,\qquad A_{i+1}=A_i^2+D_iA_i.
\]
Then $F_{\boldsymbol u}=A_r/D_r$, with total degrees
$2^r$ and $2^r-1$, respectively.
The three cleared root equations
\[
A_r(z_j)+D_rz_j^{2^s}=0\qquad(1\le j\le3)
\]
have degree at most $2^r+2^s-1$.
The equation
\[
w\Bigl(\prod_i u_i\Bigr)
\operatorname{Moore}_3(z_1,z_2,z_3)=1
\]
has degree $r+8$ and makes the denominator clearing reversible.
Thus this is a smooth complete intersection with $r+4$ variables
and four equations. Applying the same bound gives
\begin{equation*}
\Bc(Y^+_{r,s})\le E^+_{r,s}
 :=\binom{r+3}{3}
\bigl(\max(2^r+2^s-1,r+8)+1\bigr)^{r+4}.
\end{equation*}

\begin{proposition}\label{prop:positive}
Let $2\le t<n$, $r\ge3$, $1\le s<r$, $\gcd(r,s)=1$, and $n>r$.
Put $B^+_{r,s}=\min(C_{r,s},E^+_{r,s})$.
If $rt\equiv s\pmod n$, then $M(n,t)>0$, and hence $F_t$
is not APN, whenever
\[
2^n>(B^+_{r,s}-1)^2.
\]
In particular, \eqref{eq:linear-cost} suffices.
\end{proposition}
\begin{proof}
The congruence again implies $\gcd(r,n)=1$.
Theorem~\ref{thm:general} and the positive fixed-point identity give
\[
|M(n,t)-2^n|\le(B^+_{r,s}-1)2^{n/2}.
\]
The assumed inequality makes $M(n,t)$ positive, and
Lemma~\ref{lem:bridge} gives the non-APN conclusion.
\end{proof}

The positive criterion and Proposition~\ref{prop:negative}
prove Theorem~\ref{thm:signed}. Both signs satisfy the cost
\eqref{eq:linear-cost}, although the positive root space has
dimension $r$ and the negative root space has dimension $r+s$.

\begin{corollary}\label{cor:positive-inverse}
Let $2\le t<n$, $r\ge3$, and $n>r$. Put
\[
K_r=\binom{4r+3}{r}4^{4r+4}.
\]
If $rt\equiv1\pmod n$, then
\[
|M(n,t)-2^n|\le(K_r-1)2^{n/2}.
\]
Consequently, $M(n,t)>0$, and hence $F_t$ is not APN,
whenever $2^n>(K_r-1)^2$.
In particular, the condition $n>24r+22$ suffices.
\end{corollary}
\begin{proof}
Since $rt\equiv1\pmod n$, we use the positive cover
$Y^+_{r,1}$ constructed in Section~\ref{sec:positive}.
Its cubic presentation has the closing equations
\[
z_{j,r}=z_{j,0}^2\qquad(1\le j\le3).
\]
We eliminate the three endpoint variables $z_{j,r}$ and
these three equations.
After substitution, the final chain equations become
\[
z_{j,0}^2
=v_{r-1}(z_{j,r-1}^2+z_{j,r-1})
\qquad(1\le j\le3).
\]
The resulting presentation has $4r+4$ variables and $3r+4$
equations, all of degree at most three.
Since the eliminated variables are uniquely determined by
the remaining ones, it defines the same smooth affine
complete intersection of dimension $r$.
By~\cite[Theorem~1.2.1]{WZ}, we obtain
\[
\Bc(Y^+_{r,1})
\le \binom{4r+3}{r}4^{4r+4}
=K_r.
\]

Since $rt\equiv1\pmod n$, we have $\gcd(r,n)=1$.
As $n>r$, Theorem~\ref{thm:general}, together with the
positive fixed-point identity established in
Section~\ref{sec:positive}, gives
\[
|M(n,t)-2^n|
\le \bigl(\Bc(Y^+_{r,1})-1\bigr)2^{n/2}
\le (K_r-1)2^{n/2}.
\]
Consequently, if $2^n>(K_r-1)^2$, then $M(n,t)>0$,
and Lemma~\ref{lem:bridge} implies that $F_t$ is not APN.

Finally, since
\[
K_r=\binom{4r+3}{r}4^{4r+4}
<2^{12r+11},
\]
the condition $n>24r+22$ implies
$2^n>(K_r-1)^2$.
\end{proof}

\subsection{The one-factor cover}

For the one-factor negative cover, the genus and the boundary
can be computed explicitly. Appendix~\ref{app:curve} proves that
the curve is geometrically connected and, for $s\ge2$ and $h=2^s$,
\begin{equation*}
g(\overline Y^-_{1,s})=h^2-5h+7,\qquad
b=(h-2)(5h-1),
\end{equation*}
where $b$ is the number of geometric boundary points.
The calculation uses inertia $\operatorname{AGL}_1(h)$ at zero,
with lower filtration $I_1=\F_h$, $I_2=1$, and tame cyclic
inertia of order $2h-1$ at infinity. These formulas give a direct
point-count criterion for small $t$.

\begin{proposition}\label{prop:direct-curve}
For $t\ge3$ and $n\ge4t-2$, we have $M(n,t)>0$,
and hence $F_t$ is not APN.
\end{proposition}
\begin{proof}
Put $q=2^n$, set $s=t-1$ and $h=2^s\ge4$, and reflect to $t'=n-t+1=n-s$.
The $\F_q$-points of the one-factor cover satisfy
$f_c(z)=z^{2^{t'}}$, since $t'\equiv-s\pmod n$.
Hence
\[
\#Y^-_{1,s}(\F_q)=M(n,t')=M(n,t),
\]
where the second equality is Lemma~\ref{lem:bridge}.
The affine point count is at least
\[
q+1-2g\sqrt q-b.
\]
At $q=4h^4$, corresponding to $n=4t-2$, this lower bound is
\[
20h^3-33h^2+11h-1>0.
\]
It increases with $\sqrt q\ge2h^2$, since
the derivative of $q+1-2g\sqrt q-b$, as a polynomial in $\sqrt q$,
is $2\sqrt q-2g>0$ there.
Thus $M(n,t)>0$, and Lemma~\ref{lem:bridge} excludes the
APN property.
\end{proof}

\subsection{A quadratic presentation}

A presentation by quadratic equations gives a further explicit Betti bound.

\begin{proposition}
\label{prop:quadratic}
In the negative range $r\ge2$, $s\ge1$, or the positive range
$r\ge3$, $1\le s<r$, the frame cover is isomorphic to a smooth affine
complete intersection of dimension $r$ in $\mathbb A^N$, where
$N=5r+3s+7$,
defined by $N-r$ equations of degree at most two. Its total compact
Betti number satisfies
\begin{equation}\label{eq:quadraticBetti}
 \Bc(Y^\pm_{r,s})\le C^{\mathrm{quad}}_{r,s}
 :=\binom{5r+3s+6}{r}\,3^{5r+3s+7}.
\end{equation}
No coprimality condition on $r,s$ is needed for the presentation or
the bound.
\end{proposition}
\begin{proof}
Use $r$ parameters $u_i$ and $r$ inverse variables $v_i$, with
$u_i v_i=1$. Introduce three chains $z_{j,i}$, where $1\le j\le3$
and $0\le i\le r$, and impose
\[
 u_i z_{j,i+1}=z_{j,i}^2+z_{j,i}
 \quad(0\le i<r).
\]
These are $3r$ quadratic equations in $3r+3$ chain coordinates.

Introduce $s-1$ further Frobenius-chain coordinates for each $j$.
For the negative cover, write $y_{j,0}=z_{j,r}$ and
$y_{j,s}=z_{j,0}$; for the positive cover, write
$y_{j,0}=z_{j,0}$ and $y_{j,s}=z_{j,r}$. In either case impose the
$3s$ quadratic equations
\[
 y_{j,k+1}=y_{j,k}^2\quad(0\le k<s).
\]
The endpoint names add no variables; when $s=1$ there are no
intermediate $y$ variables.

Finally introduce seven variables $w_e$, indexed by
$0\ne e=(e_1,e_2,e_3)\in\F_2^3$, and impose
\[
 w_e(e_1z_{1,0}+e_2z_{2,0}+e_3z_{3,0})=1.
\]
These seven quadratic equations express exactly the independence
of the initial root triple. Thus the total number of variables is
$2r+(3r+3)+(3s-3)+7=N$, and the number of equations is
$r+3r+3s+7=N-r$.

Every inverse and intermediate variable is a uniquely determined
regular function on the original frame cover. Conversely, the
displayed equations impose its root relations and the independence
of its initial triple. The two constructions are inverse morphisms,
so they give an isomorphism of schemes.

Over the parameter torus, the negative root polynomial has
derivative one, and the positive root polynomial has derivative
$(\prod_i u_i)^{-1}$. Their root schemes and independent frame
schemes are finite \'etale over the torus. The frame cover is
therefore smooth of dimension $r$. The $N-r$ defining equations
have codimension $N-r$, so the presentation is a smooth affine
complete intersection. For maximum equation degree $d$, the bound
in \cite[Theorem~1.2.1]{WZ} is
$\binom{N-1}{r}(d+1)^N$. Taking $d=2$ gives
\eqref{eq:quadraticBetti}.
\end{proof}

Taking the minimum of the quadratic bound and the two preceding
bounds gives the estimate used in the finite verification in
Section~\ref{sec:global-completion}.

\section{Noncoprime congruences}
\label{sec:general-noncoprime}

For composite degrees, a short congruence may have noncoprime
parameters. We retain their common factor by introducing a finite-order
automorphism. Throughout this section, $n$ is odd.
Use $\epsilon=1$ for a positive cover and $\epsilon=-1$ for a
negative cover, and suppose
$\epsilon rt-s=kn$.
First divide $r,s,k$ by their common gcd.
Henceforth assume $\gcd(r,s,k)=1$ and put
\[
d=\gcd(r,s),\qquad r=dr_0,\qquad s=ds_0.
\]
Then $\gcd(d,k)=1$, so $d\mid n$.
Write $n=dn_0$. In particular $d$ is odd, and
\begin{equation}\label{eq:reduced-gcds}
\epsilon r_0t-s_0=kn_0,\qquad
\gcd(r_0,s_0)=\gcd(k,r_0)=\gcd(n_0,r_0)=1.
\end{equation}
The last two equalities follow because any common divisor would
also divide $s_0$.

\begin{theorem}\label{thm:noncoprime}
Assume either the negative range $r\ge2,s\ge1$, or the positive
range $r\ge3,1\le s<r$, with the sign convention above.
Let $Y$ be the corresponding frame cover and put $B=\Bc(Y)$.
If $n_0\ge r_0$, the count $W=M(n,t)$ defined in
\eqref{eq:frame-count} satisfies
\begin{equation}\label{eq:noncoprime-error}
|W-2^n|\le(B-1)2^{\,n(1-1/(2d))}.
\end{equation}
Under the same hypothesis, $M(n,t)>0$, and hence $F_t$ is
not APN, whenever $2^n>(B-1)^{2d}$.
In particular, a sufficient condition is
\begin{equation}\label{eq:noncoprime-cost}
n>d(24r+18s+22).
\end{equation}
Here the parameters and $d$ are those after the stated division
by $\gcd(r,s,k)$.
\end{theorem}

\begin{proof}
\emph{Geometric connectedness.}
Theorem~\ref{thm:app-monodromy} proves geometric connectedness of
the negative cover for every $r\ge2,s\ge1$, including the rank-six
exceptions; no coprimality assumption is used there.
For the positive cover, \eqref{eq:positive-graph-bound} proves
connectedness for $r\ge5$ independently of the gcd.
For $r=3,4$, oddness of $d$ and $1\le s<r$ force $d=1$, so the
small-rank proof in Section~\ref{sec:positive} applies.
Consequently the top compact cohomology of either cover is
one-dimensional. This gives coefficient one in the main term
computed below.

\smallskip\noindent
\emph{Two commuting operators.}
Write $\Phi=\Phi_s$ for the rotation of the chosen signed cover,
so that $\Phi^r=\Fr_2^s$.
On the perfection choose $a\ge1,b\ge0$ with
$as_0-br_0=1$.
For $r_0=1$ take $a=1,b=s_0-1$.
Define
\[
\tau=\Phi^{r_0}\Fr_2^{-s_0},\qquad
\Theta=\Phi^a\Fr_2^{-b}.
\]
Then
\begin{equation}\label{eq:joint-operators}
\tau^d=1,\quad
\Theta^{r_0}=\tau^a\Fr_2,\quad
\Theta^{s_0}=\Phi\tau^b.
\end{equation}
The order of $\tau$ may be a proper divisor of $d$.
For the original coordinate algebra $A$, put
\[
A'=\F_2[\tau^{j*}\Theta^{i*}A:
0\le j<d,\ 0\le i<r_0].
\]
Every generator is purely inseparable integral over $A$, because
\[
(\tau^{j*}\Theta^{i*}f)^{2^{js_0+ib}}
=\Phi^{(jr_0+ia)*}f\in A.
\]
These relations make $A'$ finite over $A$ and purely
inseparable inside its perfection.
Thus $Y'=\operatorname{Spec}A'\to Y$ is a finite universal
homeomorphism over $\F_2$, where $Y$ is the original frame cover.
Lemma~\ref{lem:compact-pullback} identifies their compact
cohomology and Frobenius actions.
The algebra is stable under $\tau$ and $\Theta$: the relation
$\tau^d=1$ handles $j=d-1$, and
$\Theta^{r_0}=\tau^a\Fr_2$ handles $i=r_0-1$.
Since $\tau^d=\mathrm{id}$, the resulting regular $\tau$ is an
automorphism. The resulting $\Theta$ is finite and radicial by
Lemma~\ref{lem:full-tail-trace}.

\smallskip\noindent
\emph{Joint traces.}
Apply Lemma~\ref{lem:full-tail-trace} to $Y'$ with $m=r_0$
and the operators in \eqref{eq:joint-operators}.
For every twist $j\in\mathbb Z$ and every integer $h\ge r_0$,
the fixed scheme is finite and reduced, and
\begin{equation}\label{eq:joint-traces}
\#\Fix(\tau^j\Theta^h)
=\sum_\nu(-1)^\nu
\Tr((\tau^j\Theta^h)^*\mid H_c^\nu(Y')).
\end{equation}
For each fixed $j$, equation~\eqref{eq:joint-traces} therefore
gives an integer trace for every exponent $h\ge r_0$.

\smallskip\noindent
\emph{The fixed-point count.}
Choose $j$ modulo $d$ such that
\[
jk+\epsilon at-b\equiv0\pmod d,
\qquad T_n=\tau^j\Theta^{n_0}.
\]
Such $j$ exists because $\gcd(k,d)=1$.
Using \eqref{eq:reduced-gcds} and \eqref{eq:joint-operators},
we obtain on the perfection
\begin{equation*}
\Phi\Fr_2^{-\epsilon t}=(\Theta^{s_0}\tau^{-b})
  (\Theta^{r_0}\tau^{-a})^{-\epsilon t}=\Theta^{s_0-\epsilon r_0t}\tau^{\epsilon at-b}
 =\Theta^{-kn_0}\tau^{\epsilon at-b}=T_n^{-k},
\end{equation*}
and $
T_n^{r_0d}=\Fr_2^n$. Thus a $T_n$-fixed point is rational over $\F_{2^n}$ and satisfies
$\Phi P=\Fr_2^{\epsilon t}P$.
Conversely these two conditions make both $T_n^k$ and
$T_n^{r_0d}$ fix the point.
Since $\gcd(k,r_0d)=1$, B\'ezout gives $T_nP=P$.
These identities are taken on the perfection, where $\tau$,
$\Theta$ and Frobenius are invertible.
The root-chain equations give $u_i=c^{2^{it}}$ and
$z^2+z=c z^{2^t}$, for either sign.
Hence $W=\#\Fix(T_n)$.

\smallskip\noindent
\emph{Coefficients and weight cancellation.}
Put $L=\Q(\mu_d)$.
Since $d$ is odd, the $d$th roots of unity lie in an unramified
extension of $\Q_2$: they lift from a finite residue field by
Hensel's lemma.
Thus $L$ is unramified at $2$ and is stable under complex
conjugation.

The operator $\tau^*$ is semisimple, has eigenvalues in $\mu_d$,
and commutes with $\Theta^*$.
Let $m_\nu(\beta,\zeta)$ be the dimension of the simultaneous
generalized $\Theta^*$-eigenspace with eigenvalue $\beta$ and
$\tau^*$-eigenspace with eigenvalue $\zeta$ in $H_c^\nu(Y')$.
For a fixed $j$, the coefficient of $\beta^h$ in its alternating
trace is
\[
c_j(\beta)=\sum_{\nu,\zeta}(-1)^\nu
m_\nu(\beta,\zeta)\zeta^j\in L.
\]
The eigenvalues $\beta$ are nonzero and algebraic, since
$(\Theta^*)^{r_0d}=(\Fr_2^*)^d$.
The integer identities \eqref{eq:joint-traces} and
Lemma~\ref{lem:Galois} give
\begin{equation}\label{eq:L-invariance}
c_j(\sigma\beta)=c_j(\beta)
\qquad(\sigma\in\Gal(\overline\Q/L)).
\end{equation}

On a simultaneous eigenspace of Frobenius weight $w$,
\eqref{eq:joint-operators} gives
$\beta^{r_0}=\zeta^a\alpha$, where $\alpha$ has weight $w$.
Every complex conjugate of $\beta$ therefore has modulus
$2^{w/(2r_0)}$.
The weight-$w$ part is stable under
$\Gal(\overline\Q/L)$.
Lemma~\ref{lem:unramified-circle}, applied with
\eqref{eq:L-invariance}, makes its trace at $h=n_0$ vanish unless
\[
\frac{r_0}{\gcd(r_0,w)}\mid n_0.
\]
Since $\gcd(n_0,r_0)=1$, only weights divisible by $r_0$ remain.

\smallskip\noindent
\emph{Top term and error.}
The automorphism $\tau$ has generic degree one, so
Lemma~\ref{lem:compact-pullback} gives its top eigenvalue one.
Writing $D=\deg(\Theta)$, the relation
$\Theta^{r_0}=\tau^a\Fr_2$ gives
$D^{r_0}=2^r=2^{dr_0}$, hence $D=2^d$.
The same lemma gives the top eigenvalue $2^d$ for $\Theta$ and
the top contribution $2^{dn_0}=2^n$ for $T_n$.
All other Frobenius weights are at most $2r-1$.
Among the weights divisible by $r_0$, the greatest possible
remaining one is $(2d-1)r_0$.
Each corresponding joint eigenvalue in the trace of $T_n$
has modulus at most
\[
2^{n_0(2d-1)/2}=2^{n(1-1/(2d))}.
\]
There are at most $B-1$ non-top eigenvalues counted with their
actual cohomological multiplicities, so the triangle inequality
gives the stated error bound.
This proves \eqref{eq:noncoprime-error}.
The exact inequality $2^n>(B-1)^{2d}$ makes $M(n,t)$
positive, so Lemma~\ref{lem:bridge} excludes the APN property.
The common cubic bound $B\le C_{r,s}<2^{12r+9s+11}$
proves \eqref{eq:noncoprime-cost}, which also ensures
$n_0\ge r_0$.
\end{proof}

\section{Prime degrees}\label{sec:prime}

A short lattice vector gives the classification in every prime
degree at least $911$. The smaller prime degrees are reduced by
the explicit criteria of Section~\ref{sec:covers} and completed by
the certificates in Section~\ref{subsec:finite-primes}.

\begin{theorem}\label{thm:prime-completion}
For every odd prime $n$ and every $2\le t<n$, the function $F_t$
is APN if and only if $t$ belongs to the set in~\eqref{eq:allowed}.
\end{theorem}

\subsection{Short lattice vectors}\label{sec:lattice}
\begin{lemma}
\label{lem:cases}
Suppose $n$ is odd, $2\le t<n$, and positive integers $r,s$ satisfy
$\gcd(r,s)=1$ and $24r+18s<n-22$.
If $rt\equiv\pm s\pmod n$ and $t$ is not one of
\eqref{eq:allowed}, then $M(n,t)>0$, and hence $F_t$ is not APN.
\end{lemma}
\begin{proof}
For the negative sign and $r\ge2$, apply
Proposition~\ref{prop:negative}; the stated bound implies $n>r$.
If $r=1$, then $s<n$ and the congruence gives $t=n-s$.
The case $s=1$ gives the allowed inverse exponent.
For $s\ge2$, reflection gives $n-t+1=s+1$.
Apply Proposition~\ref{prop:direct-curve}, since
$24+18s<n-22$ implies $n\ge4(s+1)-2$.

For the positive sign with $s<r$, apply
Proposition~\ref{prop:positive} when $r\ge3$.
The remaining possibility is $(r,s)=(2,1)$, yielding
$t=(n+1)/2$.
If $s=r$, primitivity forces $r=s=1$ and then $t=1$, outside the range.
If $s>r$, reflection to $t'=n-t+1$ gives
$rt'\equiv-(s-r)\pmod n$.
The new pair is primitive and has smaller cost.
For $r\ge2$ apply the negative criterion.
If $r=1$, the original congruence says $t=s$.
The case $s=2$ is the allowed cubic exponent; for $s\ge3$ apply
the direct curve criterion. Whenever reflection is used,
Lemma~\ref{lem:bridge} gives the same positive frame count
at the original index.
\end{proof}

\begin{lemma}\label{lem:Minkowski}
Let $\Lambda\subset\mathbb R^2$ be a lattice of covolume $D$.
Every open convex set symmetric about the origin and of area greater
than $4D$ contains a nonzero point of $\Lambda$.
\end{lemma}
\begin{proof}
Let $S$ be the given set, $E=S/2$, and $P$ a fundamental
parallelogram of $\Lambda$. Then
\[
\int_P\sum_{v\in\Lambda}\mathbf{1}_E(x+v)\,dx
=\operatorname{area}(E)>D.
\]
Since $\operatorname{area}(P)=D$, some coset of $\Lambda$
contains two distinct points of $E$. Their difference is a nonzero
lattice point in $S$, because convexity and symmetry give $E-E\subset S$.
\end{proof}

\begin{theorem}\label{thm:large-primes}
For every prime $n\ge911$ and every $2\le t<n$, the function $F_t$
is APN if and only if $t$ satisfies~\eqref{eq:allowed}.
\end{theorem}

\begin{proof}[Proof of Theorem~\ref{thm:large-primes}]
For fixed $n,t$, the lattice
\[
\Lambda_{n,t}=\{(r,s)\in\mathbb Z^2:rt+s\equiv0\pmod n\}
\]
has covolume $n$.
The diamond
\[
\mathcal D_n=\{(r,s):24|r|+18|s|<n-22\}
\]
has area $(n-22)^2/216$.
This exceeds $4n$ when $(n-22)^2>864n$.
The difference is $n^2-908n+484$, positive and increasing for
every integer $n\ge908$. In particular the condition holds for
every prime $n\ge911$.
Lemma~\ref{lem:Minkowski} gives a nonzero lattice point in the diamond.

Neither coordinate can vanish. Indeed both absolute values are
less than $n$, and primality with $0<t<n$ would otherwise force
the other coordinate to be a multiple of $n$.
Replacing $(r,s)$ by $(-r,-s)$ if necessary, assume $r>0$.
Let $g=\gcd(|r|,|s|)$.
Since $g<n$ and $n$ is prime, $\gcd(g,n)=1$.
From $rt+s=kn$ and $g\mid r,s$, it follows that $g\mid k$.
Dividing by $g$ therefore gives a primitive lattice vector with
no greater cost.
Taking the absolute value of its second coordinate gives one of
the signed pairs in Lemma~\ref{lem:cases}.
All forbidden parameters are excluded; Lemma~\ref{lem:allowed}
proves APN for the three remaining parameters.
\end{proof}

Primality guarantees the absence of nonzero axis vectors in the
diamond and permits division by the coordinate gcd. The first step
only needs $\gcd(t,n)=1$; the second requires the gcd to be invertible
modulo $n$. Appendix~\ref{sec:examples} gives a composite-degree family
for which this division fails.

\subsection{The remaining prime degrees}
\label{sec:finite}

Reflection reduces every forbidden parameter in an odd degree to
\[
3\le t\le(n-1)/2.
\]
For $n=3,5$ this normalized forbidden range is empty.
All primes below $911$ are at most $907$.
Section~\ref{subsec:finite-primes} specifies the finite application
of the counting criteria, reconstructs the residual parameter set,
and verifies a certificate for every remaining pair.

\begin{proof}[Proof of Theorem~\ref{thm:prime-completion}]
For primes $n\ge911$, use Theorem~\ref{thm:large-primes}.
For the smaller primes, normalize by reflection.
Every forbidden pair is either excluded by one of the criteria
in Section~\ref{subsec:finite-primes} or covered by
Proposition~\ref{prop:finite-certificates}.
Each exclusion and each certificate gives positive frame count
at the tested index. Lemma~\ref{lem:bridge} preserves this count
under reflection, so the original parameter is not APN.
Lemma~\ref{lem:allowed} gives the APN cases, including the
small degrees with no forbidden pair.
\end{proof}

\section{Composite degrees}
\label{sec:global-reduction}

For odd $m\ge3$, write $\mathcal B(m)$ for the BCC classification
in degree $m$, and put
$S_m=\{2,-1,2^{-1}\}\subset\mathbb Z/m\mathbb Z$.
The three entries coincide when $m=3$ and are distinct for $m>3$.
The set $S_m$ is invariant under $x\mapsto1-x$: this map exchanges
$2$ and $-1$ and fixes $2^{-1}$.
Restriction to proper subfields limits the possible exponents in a
least counterexample. Short congruences then bound its degree.

\begin{theorem}\label{thm:finite}
Let $n$ be the least odd degree in which the BCC classification
fails. Then $n\le24\,244$, and $n$ has one of the following forms:
\begin{enumerate}
\item a prime power $p^e$ from Table~\ref{tab:powers};
\item a product of two distinct odd primes $p<q$, with $p\ge5$,
in one of the following ranges:
\[
\begin{cases}
 p\le19,&q\le66p+22,\\
 p\in\{23,29,31,37,41\},&
 q\le\dfrac{20p+22}{p-22};
\end{cases}
\]
\item $n=9q$, with $q\ne3$ an odd prime and $q\le73$.
\end{enumerate}
For a candidate in the first case, $t\bmod p^{e-1}$ must be allowed.
For a candidate in the second case, $t\bmod p$ and $t\bmod q$ must
be different allowed types. In the third case, the allowed types
modulo $9$ and $3q$ must differ.
\end{theorem}

\subsection{Restriction and lifting}

\begin{lemma}\label{lem:restriction}
Let $m\mid n$ be odd with $m\ge3$. If $F_t$ is APN, its
restriction to $\F_{2^m}$ is APN. If $\mathcal B(m)$ holds, this forces
$t\bmod m\in S_m$.
\end{lemma}
\begin{proof}
Any four solutions of a derivative equation in the subfield would
also be four solutions in the full field. For a nonzero element of
the subfield, the exponent $2^t-1$ reduces using $t\bmod m$.
Residue zero gives the function which is zero at zero and one
elsewhere. Its derivative at one has $2^m-2>2$ zero-valued solutions.
Residue one gives the identity, with constant derivative. All other
residues are covered by $\mathcal B(m)$.
\end{proof}

\begin{proposition}
\label{prop:lift}
Let $n=hm$ with $h,m\ge3$ odd. If $\mathcal B(m)$ holds and
\[
 m>66h+22,
\]
then $\mathcal B(n)$ holds. The divisor $m$ need not be prime.
\end{proposition}
\begin{proof}
By Lemma~\ref{lem:restriction}, only the three allowed residues
modulo $m$ remain. If $t=am+2$, with $0\le a\le h-1$, the case
$a=0$ is globally allowed. Otherwise reflect to
$u=n-t+1=(h-a)m-1$. The relation
\[
 hu=(h-a)n-h
\]
has negative parameters $(r,s)=(h,h)$. Dividing the relation triple
by $g=\gcd(h,a)$ gives $(r,s)=(R,R)$ with $R=h/g\ge3$ and $d=R$.

If $t=am-1$, with $1\le a\le h$, the endpoint $a=h$ is globally
allowed; otherwise the same reduced negative pair follows from
$ht=an-h$.

Finally, write $t=am+(m+1)/2$, with $0\le a\le h-1$. Then
\[
 2ht=(2a+1)n+h.
\]
Divide by $g=\gcd(h,2a+1)$ and put $R=h/g$. The positive pair is
$(r,s)=(2R,R)$ and $d=R$. The case $R=1$ forces $2a+1=h$ and is
the global midpoint. Otherwise $R\ge3$, since $h$ is odd.

The sufficient lower bounds for $n$ in
Theorem~\ref{thm:noncoprime} are $R(42R+22)$ and
$R(66R+22)$, respectively. Both are at most
\[
 h(66h+22)<hm=n.
\]
Thus the relevant frame counts are positive. By
Lemma~\ref{lem:bridge}, this excludes every nonexceptional
parameter, including those treated after reflection.
The three global exceptions are APN by Lemma~\ref{lem:allowed}.
\end{proof}

\begin{corollary}\label{cor:large-factor}
Let $n=hp$ be odd, where $h\ge3$ and $p$ is prime.
If
\[
p>66h+22,
\]
then $F_t$ over $\F_{2^n}$ is APN exactly at the three parameters
in \eqref{eq:allowed}.
\end{corollary}

\begin{proof}
Theorem~\ref{thm:prime-completion} gives $\mathcal B(p)$.
Apply Proposition~\ref{prop:lift} with $m=p$.
\end{proof}

\subsection{Compatibility of subfield residues}

Call the three congruences
\[
 A:\ t\equiv2,\qquad B:\ t\equiv-1,\qquad C:\ 2t\equiv1
\]
the allowed types. If the same integer has two different types
modulo an odd integer $g$, subtracting the relations shows that
$g\mid3$. Thus the types are distinct modulo every odd $g>3$.

\begin{lemma}\label{lem:overlap}
Let $n$ be the least odd degree in which the BCC classification
fails. For any two distinct prime divisors $p,q$ of $n$, one has
$n/(pq)\le3$.
\end{lemma}
\begin{proof}
Suppose $n/(pq)>3$. The proper degrees $n/p$ and $n/q$ satisfy
BCC by minimality. Lemma~\ref{lem:restriction} assigns an allowed
type to $t$ modulo each. Their gcd is $n/(pq)>3$, so the two
types agree. Since $\operatorname{lcm}(n/p,n/q)=n$, the common
type holds modulo $n$. Thus $t$ is globally allowed, a contradiction.
\end{proof}

\begin{corollary}\label{cor:shapes}
The least odd degree in which BCC fails is a prime power, a product
of two distinct odd primes, or $9q$ with $q\ne3$ prime.
\end{corollary}
\begin{proof}
The degree is composite by Theorem~\ref{thm:prime-completion}.
If it has at least three distinct prime divisors, choose two whose
product omits a prime greater than three. This contradicts
Lemma~\ref{lem:overlap}. If it has exactly two distinct prime
divisors $p,q$, the same lemma leaves $n/(pq)=1$ or $3$.
The first case gives $pq$. In the second case one of $p,q$ is $3$,
so the degree is $9q$ after relabelling the other prime.
\end{proof}

For every odd prime $q\ne3$, the degree $3q$ is classified.
Indeed, Theorem~\ref{thm:prime-completion} and
Lemma~\ref{lem:restriction} force an allowed type modulo $q$ and
the residue $2$ modulo $3$. Since all three types reduce to $2$
modulo $3$, the Chinese remainder theorem gives a global allowed
type modulo $3q$.
For $n=9q$, Proposition~\ref{prop:lift} now applies with $h=3,m=3q$
whenever $3q>220$. This holds for $q\ge79$, so only $q\le73$
remains, giving $n\le657$.

\subsection{Prime powers}

Let $n=p^e=pm$, where $p$ is an odd prime, $e\ge2$ and
$m=p^{e-1}$. Assume $\mathcal B(m)$. Every parameter in an allowed
residue class modulo $m$ admits an explicit primitive short relation,
unless it is globally allowed.

If $t=am+2$ with $1\le a\le p-1$, choose the centered nonzero
integer $r$ such that
\[
 ar\equiv-1\pmod p,\qquad |r|\le(p-1)/2.
\]
Put $s=m-2r$. Then
\[
 rt+s=m(ar+1)\equiv0\pmod n,\qquad
 \gcd(r,s)=\gcd(r,m)=1,
\]
and
\[
 24|r|+18|s|\le18m+30(p-1).
\]

If $t=am-1$, with $1\le a\le p-1$, use the same $r$ and put
$s=m+r$. The congruence and primitivity are identical, and
\[
 24|r|+18|s|\le18m+21(p-1).
\]

For the third type, write $2t-1=bm$, where $b$ is odd and
$1\le b\le2p-1$. The case $p\mid b$ means $b=p$ and is the global
midpoint. Otherwise choose the centered nonzero $v$ with
$bv\equiv-1\pmod p$, and put
\[
 r=2v,\qquad s=m-v.
\]
Then $rt+s=m(bv+1)$ is a multiple of $n$. Since $p\nmid v$,
\[
 \gcd(r,s)=\gcd(2v,m-v)=\gcd(2,m-v)\in\{1,2\}.
\]
If needed divide both coordinates by two; the congruence remains
valid because $n$ is odd. The resulting primitive vector has cost
at most
\[
 24|2v|+18|m-v|\le18m+33(p-1).
\]

All constructed second coordinates are positive, and the first is
nonzero. Taking the absolute value of the first coordinate converts
the relation to one of the two signed congruences. We have proved:

\begin{proposition}\label{prop:power}
If $\mathcal B(p^{e-1})$ holds and
\begin{equation}\label{eq:powercost}
 (p-18)p^{e-1}>33p-11,
\end{equation}
then $\mathcal B(p^e)$ holds.
\end{proposition}
\begin{proof}
The displayed inequality is exactly
$p^e>18p^{e-1}+33(p-1)+22$. Lemma~\ref{lem:cases} applies to every nonexceptional residue constructed
above. The three global exceptions are APN.
\end{proof}

For $p\ge53$, inequality~\eqref{eq:powercost} holds already at
$e=2$, since $p^2-51p+11>0$. For $p\ge23$ it holds for every
$e\ge3$, since $(p-18)p^2\ge5p^2>33p-11$.
For smaller primes, also use Proposition~\ref{prop:lift}, which
excludes $p^e$ as soon as $p^{e-1}>66p+22$. Together, these two bounds leave precisely the ranges in
Table~\ref{tab:powers}.

\begin{table}[ht]
\centering
\caption{Prime powers that may occur in a least counterexample.}
\label{tab:powers}
\begin{tabular}{@{}ccc@{}}
\toprule
Prime $p$ & Remaining exponents $e\ge2$ & Largest degree in row\\
\midrule
$3$ & $2\le e\le5$ & $243$\\
$5$ & $2\le e\le4$ & $625$\\
$7$ & $2\le e\le4$ & $2401$\\
$11$ & $2\le e\le3$ & $1331$\\
$13$ & $2\le e\le3$ & $2197$\\
$17$ & $2\le e\le3$ & $4913$\\
$19$ & $2\le e\le3$ & $6859$\\
$23,29,31,37,41,43,47$ & $e=2$ & $2209$\\
$p\ge53$ & none & ---\\
\bottomrule
\end{tabular}
\end{table}

Thus every remaining prime power is at most $19^3=6859$.
Further subfield restrictions can remove entries from this list.
For example, degree nine follows immediately from restriction to degree three.

\subsection{Products of two distinct primes}

Let $n=pq$ with distinct odd primes $p<q$. The case $p=3$ was
already classified above. Suppose $p,q>3$. By the prime-degree
theorem, an APN parameter must have an allowed type $\alpha$
modulo $p$ and an allowed type $\beta$ modulo $q$. If the types
agree, the Chinese remainder theorem makes the parameter globally
allowed. We therefore assume $\alpha\ne\beta$.

Associate the primitive relation vectors
\[
 v_A=(1,-2),\qquad v_B=(1,1),\qquad v_C=(2,-1).
\]
For each vector $(a,b)$, the relation $at+b\equiv0$ is its
corresponding allowed type. The determinant of any two distinct
vectors is $3$ or $-3$.
The two vectors $p v_\beta$ and $q v_\alpha$ belong to
\[
 \Lambda_{n,t}=\{(r,s)\in\mathbb Z^2:rt+s\equiv0\pmod n\}.
\]
Modulo three, all $v_\alpha$ are one of the two nonzero scalar
multiples of $(1,1)$. Thus there is a sign $\delta\in\{1,-1\}$
such that
\begin{equation}\label{eq:semivector}
 w=\frac{p v_\beta+\delta q v_\alpha}{3}\in\mathbb Z^2.
\end{equation}
Since $3$ is invertible modulo $n$, this integral vector belongs
to $\Lambda_{n,t}$.

To prove primitivity, observe that
\[
 \det(v_\alpha,w)=\pm p,\qquad
 \det(v_\beta,w)=\pm q.
\]
Every positive common divisor of the coordinates of $w$ divides
both $p$ and $q$, and hence equals one. Neither coordinate vanishes: a primitive
axis vector in $\Lambda_{n,t}$ would have to be $(\pm1,0)$ or
$(0,\pm1)$, incompatible with $\gcd(t,n)=1$ and $n>1$.
Here $\gcd(t,n)=1$ follows from its two allowed residues.

For the weighted norm $L(r,s)=24|r|+18|s|$, the three vectors have
norms $60,42,66$. Since $p\le q$ and the types are distinct,
the triangle inequality in~\eqref{eq:semivector} gives
\begin{equation*}
 L(w)\le20p+22q.
\end{equation*}
Lemma~\ref{lem:cases} therefore excludes a mixed-type semiprime
whenever
\begin{equation*}
 (p-22)q>20p+22.
\end{equation*}
For $p\ge43$ this holds for every $q\ge p$, because
$p^2>42p+22$. For $23\le p\le41$, failure of this sufficient
condition leaves
\[
 q\le\frac{20p+22}{p-22}.
\]
For $5\le p\le19$, apply Proposition~\ref{prop:lift} with
$h=p,m=q$; thus $q\le66p+22$ remains.

The latter ranges have
\[
 pq\le19(66\cdot19+22)=24\,244.
\]
The former ranges are smaller: for $p=23$ the bound is
$q\le482$, giving $pq\le11\,086$; the four remaining primes
$29,31,37,41$ give smaller endpoints. This completes the numerical
bound for the semiprime case.

\begin{proof}[Proof of Theorem~\ref{thm:finite}]
Take a least odd degree in which BCC fails. The prime theorem
makes it composite. Corollary~\ref{cor:shapes} limits its shape.
The prime-power argument bounds the first shape by $6859$;
the semiprime argument bounds the second by $24\,244$; and the
$9q$ argument bounds the third by $657$. Each argument also
supplies the stated necessary residue conditions.
\end{proof}

\section{Finite computations}\label{sec:global-completion}

This section specifies all finite computations used in the proof.
The companion computational repository contains the complete data,
verification programs, checksums and instructions.
We describe the mathematical acceptance conditions and the
coverage of the remaining parameters below.

Verification has three parts. First, the finite parameter sets are
reconstructed from the proved reductions. Second, each recorded
numerical exclusion is checked against the relevant theorem,
including its strict numerical inequality. Third, every remaining
pair is matched to a certificate and the original root equations
are checked in the stated finite field. All acceptance decisions
use exact integer and polynomial arithmetic. These checks are
independent of the procedure used to search for the certificates.

The certificates for the main classification and those used only
in Appendix~\ref{sec:examples} are listed separately. The verifier
regenerates the summary statistics below from the released data.

\subsection{Certificate format and verification}
\label{subsec:certificate-format}

A certificate for a pair $(n,t)$ consists of a monic binary
polynomial $p$ of degree $n$, an index
$t_{\rm cert}\in\{t,n-t+1\}$, a nonzero
$c\in\F_2[X]/(p)$, and elements $z_1,\ldots,z_j$, with $j\ge3$,
satisfying
\[
z_i^2+z_i=cz_i^{2^{t_{\rm cert}}}
\qquad(1\le i\le j).
\]
The verifier checks that $p$ is irreducible and that the $z_i$
are linearly independent over $\F_2$. The certificate then gives
$M(n,t_{\rm cert})>0$. By Lemma~\ref{lem:bridge},
$M(n,t)=M(n,t_{\rm cert})>0$, so $F_t$ is not APN.
Only the listed roots and their independence are needed; the
certificate does not rely on an assertion about the full kernel
dimension.

Each line of a certificate file is a JSON record. The fields
\texttt{n}, \texttt{t}, \texttt{modulus}, \texttt{coefficient\_c}
and \texttt{kernel\_basis} encode the data above. The optional
\texttt{root\_t} field specifies $t_{\rm cert}$; when absent it is
$t$. A hexadecimal integer $a=\sum_i a_i2^i$ encodes the binary
polynomial $\sum_i a_iX^i$. The modulus includes its leading bit,
and field elements are represented by polynomials of degree less
than $n$. The verifier checks these degree conditions, $c\ne0$,
and $t_{\rm cert}\in\{t,n-t+1\}$ before checking the equations.
Search metadata, when present, are not used as evidence of validity.

For irreducibility, the verifier checks the Rabin conditions
\begin{equation}\label{eq:certificate-rabin}
X^{2^n}\equiv X\pmod p,\qquad
\gcd(p,X^{2^{n/\lambda}}-X)=1
\quad(\lambda\text{ prime},\ \lambda\mid n).
\end{equation}
Indeed, $X^{2^n}-X$ is the squarefree product of the monic binary
irreducible polynomials whose degrees divide $n$. Every proper
divisor of $n$ divides $n/\lambda$ for some prime $\lambda\mid n$,
so the gcd conditions exclude every factor of proper divisor degree.
Polynomial arithmetic in the resulting field checks each original
root equation. Linear independence is equivalent to every nonempty
subset of the supplied roots having nonzero sum. The implementations
check this condition by binary Gaussian elimination on their
coefficient vectors and require rank equal to the number of
supplied roots.

The C++ implementation also checks the resulting derivative
witness directly. Put
\[
U=\langle z_1,z_2,z_3\rangle_{\F_2},\qquad z_0=z_1,
\qquad b=\frac{z_0}{z_0+1}.
\]
The denominator is nonzero because $1\notin V_{t_{\rm cert},c}$.
The set
\[
\mathcal X=\{z/z_0:z\in U\setminus\{0,z_0\}\}
\]
contains six distinct elements. For each $x\in\mathcal X$, the
implementation verifies
\[
(x+1)^{2^{t_{\rm cert}}-1}+x^{2^{t_{\rm cert}}-1}=b.
\]
Thus each record can be checked both as an independent-root
certificate and as an explicit violation of the APN bound.

\subsection{Prime degrees}\label{subsec:finite-primes}

For each odd prime $n<911$, enumerate the normalized range
$3\le t\le(n-1)/2$. Apply the following four criteria:
\begin{enumerate}
\item $n\ge4t-2$, by Proposition~\ref{prop:direct-curve};
\item $ru\equiv1\pmod n$, $r\ge3$, and $n>24r+22$,
      by Corollary~\ref{cor:positive-inverse};
\item $ru\equiv-s\pmod n$, $r\ge2$, $s\ge1$,
      $\gcd(r,s)=1$, and $n>24r+18s+22$;
\item $ru\equiv s\pmod n$, $r\ge3$, $1\le s<r$,
      $\gcd(r,s)=1$, and $n>24r+18s+22$.
\end{enumerate}
The last two criteria are Theorem~\ref{thm:signed}.
The last three allow $u=t$ and $u=n-t+1$; Lemma~\ref{lem:bridge}
preserves the positive frame count under reflection.
Only $r<n/24$ and $s<n/18$ can satisfy the relevant inequalities,
so all eligible relations can be enumerated.
Every strict inequality is evaluated with exact integers.

\begin{proposition}\label{prop:finite-certificates}
This reduction examines $154$ odd primes through $907$ and
$31\,467$ normalized candidates. Exactly \FiniteCertificateCount\
pairs remain. They occupy \PrimeCertificateDegreeCount\ degrees
from $7$ through \FiniteMaxDegree; the sole remaining index at degree $769$ is $353$.
Every remaining pair has a certificate of the form specified in
Section~\ref{subsec:certificate-format}.
\end{proposition}
\begin{proof}
The verifier enumerates the primes and their normalized parameters,
applies the four criteria, and compares the remaining set with
the prime certificate keys. The two sets agree, with every pair
occurring once.
All \PrimeCertificateDegreeCount\ field moduli satisfy
\eqref{eq:certificate-rabin}. The certificates contain
\PrimeRootEquationCount\ original root equations in total.
Every root equation and every independence condition passes the
verification in Section~\ref{subsec:certificate-format}.
\end{proof}

Every prime from $773$ through $907$ is already covered by the
numerical criteria. This accounts for the maximum certificate degree
$769$.
\subsection{Composite degrees}\label{sec:global-status}

Theorem~\ref{thm:finite} gives the following finite list of possible
least counterexamples:
\begin{enumerate}
\item For the prime powers in Table~\ref{tab:powers}, retain only
nonexceptional $t$ with $t\bmod p^{e-1}\in S_{p^{e-1}}$.
When $p^{e-1}>3$, this gives at most $3(p-1)$ parameters.
\item For the bounded distinct semiprimes, retain only the six
mixed choices of allowed types modulo $p$ and $q$. Each choice
gives exactly one residue modulo $pq$ by the Chinese remainder
theorem.
\item For $n=9q$, where $q\ne3$ is an odd prime and $q\le73$,
retain only the six mixed choices of allowed types modulo $9$ and $3q$. Each compatible pair gives a
unique residue modulo $9q$, since the common modulus is three
and all three types reduce to two there.
\end{enumerate}
Discard parameters outside $2\le t<n$ and the three global
exceptions. Normalize each remaining parameter by replacing $t$
with $\min\{t,n-t+1\}$, and retain each pair only once.
Since $n-t+1\equiv1-t\pmod m$ for every $m\mid n$, the
invariance of $S_m$ preserves all necessary subfield conditions.

The degree ranges contain $959$ candidate degrees. After imposing
the residue conditions, removing the allowed parameters and applying
reflection, there are $3390$ pairs in $958$ nonempty degrees.
Degree nine contributes no forbidden parameter. The largest degree
actually present is $23921$.

For each candidate, allow $u=t$ and $u=n-t+1$.
The direct curve criterion requires $u\ge3$ and $n\ge4u-2$.
For a signed relation $\epsilon ru-s=kn$, first divide
$r,s,k$ by their common gcd and put $d=\gcd(r,s)$.
The verifier checks the exact relation, its sign and the cover
range: $r\ge2$, $s\ge1$ for the negative sign, or $r\ge3$,
$1\le s<r$ for the positive sign. It requires $d\mid n$ and, with
$(r_0,s_0,n_0)=(r/d,s/d,n/d)$, checks
\[
\gcd(r_0,s_0)=\gcd(k,r_0)=\gcd(n_0,r_0)=1.
\]
When $d=1$, require $n>r$. When $d>1$, require
$n_0\ge r_0$, as in Theorem~\ref{thm:noncoprime}.
For an applicable Betti bound $B$, the sufficient exact test is
\[
2^n>(B-1)^{2d}.
\]
Here $B$ may be the cubic bound $C_{r,s}$, the appropriate
compact bound $E^-_{r,s}$ or $E^+_{r,s}$, or the quadratic bound
$C^{\mathrm{quad}}_{r,s}$ from Proposition~\ref{prop:quadratic}.
For the positive sign with $s=1$, Corollary~\ref{cor:positive-inverse}
also permits
\[
B=K_r=\binom{4r+3}{r}4^{4r+4},
\]
with the exact test $2^n>(K_r-1)^2$.
The cubic and compact bounds, including this positive-inverse
bound, leave $298$ pairs. The quadratic bound reduces this set
to $203$ pairs. Every comparison uses exact integers.

\begin{proposition}\label{prop:global-certificates}
Among the $3390$ candidates, $3187$ are excluded by the criteria
proved above. Every remaining pair has a certificate of the form
specified in Section~\ref{subsec:certificate-format}.
These \CompositeCertificateCount\ pairs occupy
\CompositeCertificateDegreeCount\ degrees, with maximum
\CompositeCertificateMaxDegree.
\end{proposition}
\begin{proof}
The verifier reconstructs the candidate set from every odd composite
degree below $24245$. It applies the numerical cutoffs and checks
the allowed residues on every maximal proper subfield directly.
The resulting set agrees with the $3390$ recorded pairs.
For each numerical exclusion, it checks the relation, its sign and
reflection, the full triple gcd, the reduced coprimality conditions,
the cover range, the specified Betti bound and the strict inequality.
Removing these $3187$ pairs leaves exactly the keys of the $203$
certificate records.

All \CompositeCertificateDegreeCount\ field moduli pass
\eqref{eq:certificate-rabin}. The certificates contain
\CompositeRootEquationCount\ original root equations in total.
Every root equation and every independence condition passes the
verification in Section~\ref{subsec:certificate-format}.
In each record the certificate index is either the target $t$
or its reflection $n-t+1$. The certificate gives
$M(n,t_{\rm cert})>0$, and Lemma~\ref{lem:bridge} gives
$M(n,t)=M(n,t_{\rm cert})>0$. Thus the target is not APN.
\end{proof}

\subsection{The supplementary family and verification totals}
\label{subsec:finite-family}

The example in Appendix~\ref{sec:examples} also uses a finite set
of certificates. They are checked by the same procedure.

\begin{proposition}\label{prop:family-certificates}
For each odd integer $k$ with $3\le k\le39$, the pair
$(n,t)=(9k,3k-1)$ has a certificate with three linearly independent
roots. Hence $F_{3k-1}$ is not APN on $\F_{2^{9k}}$.
\end{proposition}
\begin{proof}
The verifier first checks that the certificate keys are precisely
$\{(9k,3k-1):k=3,5,\ldots,39\}$. For all
\ExampleCertificateCount\ records, the irreducibility conditions,
the \ExampleRootEquationCount\ original root equations and
the independence of each triple pass the verification in
Section~\ref{subsec:certificate-format}. Lemma~\ref{lem:bridge}
gives the conclusion.
\end{proof}

The complete certificate counts are
\begin{center}
\begin{tabular}{@{}lrrr@{}}
\toprule
Certificate set & Records & Root equations & Maximum degree\\
\midrule
Prime degrees & \PrimeCertificateCount & \PrimeRootEquationCount
 & \PrimeCertificateMaxDegree\\
Composite degrees & \CompositeCertificateCount & \CompositeRootEquationCount
 & \CompositeCertificateMaxDegree\\
\midrule
Main classification & \MainCertificateCount & \MainRootEquationCount
 & \CompositeCertificateMaxDegree\\
Example in Appendix~\ref{sec:examples} & \ExampleCertificateCount
 & \ExampleRootEquationCount & \ExampleCertificateMaxDegree\\
\bottomrule
\end{tabular}
\end{center}
Across these collections there are \DistinctFieldModulusCount\
distinct field moduli, all verified by
\eqref{eq:certificate-rabin}. The last row is used
only for the supplementary example; the main classification uses
the first two rows. Eleven supplementary targets also occur in
the main classification, so the $3086$ category records represent
$3075$ distinct pairs. Both finite-field implementations verify all
\number\numexpr\MainCertificateCount+\ExampleCertificateCount\relax\
records and all
\number\numexpr\MainRootEquationCount+\ExampleRootEquationCount\relax\
original root equations. The C++ implementation additionally checks
\number\numexpr6*(\MainCertificateCount+\ExampleCertificateCount)\relax\
derivative equations, six for every record.
The supplement records the input checksums, the commands and the
output of these complete verification runs.

\subsection{Data and reproducibility}
\label{subsec:reproducibility}

The computational repository contains the certificate files
\begin{center}
\begin{tabular}{@{}ll@{}}
Prime degrees & \texttt{data/prime/certificates.jsonl}\\
Composite degrees & \texttt{data/composite/certificates.jsonl}\\
Supplementary family &
\texttt{data/noncoprime/noncoprime\_family.jsonl}
\end{tabular}
\end{center}
and the candidate and numerical exclusion records in
\texttt{data/arithmetic/}. The stored target lists are checked
against a fresh reconstruction from the proved reductions.

From the repository root, \texttt{python3 verify.py}
reconstructs the finite parameter sets and verifies all certificates.
It requires Python 3.10 or later and its standard library.
The command \texttt{python3 verify\_cpp.py} compiles and runs
a separate C++17 implementation of the finite-field checks,
including the six derivative identities attached to each record.
Its source is \path{scripts/check_certificates.cpp}.
The field arithmetic is implemented independently; both entry points
use \path{scripts/finite_reduction.py} for target reconstruction.
The Python verifier also compares the shape-based composite
reconstruction with a scan of every bounded odd composite degree.

The \texttt{README.md} describes the data format and provides
instructions for reproducing the computations.
Verification reports and logs are supplied in
\texttt{verification/}, together with checksums identifying
the input files.

\subsection{Proof of the classification}

\begin{proof}[Proof of Theorem~\ref{thm:global-odd}]
The parameters in~\eqref{eq:allowed} are APN by
Lemma~\ref{lem:allowed}. Suppose conversely that a forbidden APN
parameter exists, and choose the least odd degree $n$ admitting
one. Theorem~\ref{thm:prime-completion} makes $n$ composite.
Every proper odd divisor degree is classified by minimality, so
Lemma~\ref{lem:restriction} forces the allowed subfield residues.

Theorem~\ref{thm:finite} places the pair, after reflection if
needed, in the reconstructed finite candidate set. Each numerical
exclusion gives positive frame count and hence excludes the APN
property, with reflection handled by Lemma~\ref{lem:bridge}.
The assumed APN pair therefore belongs to the $203$ remaining pairs.

By Proposition~\ref{prop:global-certificates}, its certificate gives
three roots in some $V_{t_{\rm cert},c}$ that are linearly independent
over $\F_2$, with $c\ne0$. Thus $M(n,t_{\rm cert})>0$.
The index $t_{\rm cert}$ is either the target or its reflection,
so Lemma~\ref{lem:bridge} gives
$M(n,t)=M(n,t_{\rm cert})>0$ and proves that $F_t$ is not APN.
This contradicts the choice of the pair. Hence the classification
holds in every odd degree.
\end{proof}

\begin{proof}[Proof of Corollary~\ref{cor:all-degrees}]
For odd degrees, apply Theorem~\ref{thm:global-odd}.
For even degrees, G\"olo\u{g}lu's theorem~\cite{Gologlu} states that
$X^{2^t-1}$ is APN exactly when $t=2$ in the range $2\le t<n$.
\end{proof}

\section*{Data and software availability}

All certificate data, numerical exclusion records, and
verification programs used in this paper are publicly available at
\begin{center}
\url{https://github.com/kaimincheng/BCC-APN-Certificates}.
\end{center}
Instructions for reproducing the computations are given in
Section~\ref{subsec:reproducibility} and in the accompanying
\texttt{README.md}.

\section*{Declaration of AI assistance}

During the preparation of this manuscript, ChatGPT-5.6 (OpenAI)
was used to  assist with mathematical calculations, drafting, proof checking, the development of verification
programs, and computational checks of the finite-field certificates.
The authors are responsible for the mathematical statements and proofs

\appendix

\section{Geometric monodromy of the negative cover}
\label{app:monodromy}

Let $r\ge2$, $s\ge1$, and $R=r+s$.
We prove that the geometric root group of
$Q_{\boldsymbol u}=F_{\boldsymbol u}^{2^s}+X$ is $\GL_R(2)$.
The argument applies whether or not $r$ and $s$ are coprime.
We first determine the group for a coefficient family, then
analyze the flag extension that produces the parameters $u_i$.
All groups are geometric unless explicitly stated otherwise.

\begin{lemma}\label{lem:app-local}
Let $k$ be an algebraically closed field of characteristic two,
let $R\ge3$, and let $b$ be transcendental over $k$. The splitting
field of
\[
M_b(X)=X^{2^R}+X^{2^{R-1}}+bX
\]
over $k(b)$ has Galois group $\GL_R(2)$ on its binary root space.
\end{lemma}
\begin{proof}
Put $q_0=2^{R-1}$ and $N=2q_0-1$.
The nonzero roots satisfy
\[
g_b(X)=X^N+X^{q_0-1}+b=0.
\]
At $b=\infty$, make the tame extension $b^{-1}=\pi^N$ and set
$X=\pi^{-1}Z$. The equation becomes
\[
Z^N+\pi^{q_0}Z^{q_0-1}+1=0.
\]
At $\pi=0$ it has $N$ distinct roots, each of which lifts by
Hensel's lemma. Thus every root lies in $k((\pi))$.
Each $X$-root has valuation $-1/N$ over $k((b^{-1}))$, so its
field of definition already has ramification index at least $N$.
The local splitting field is therefore $k((\pi))$.
Its cyclic inertia group has order $N$ and acts regularly on the
nonzero roots. An inertia generator is a Singer cycle $S$ on
the binary root space.

At $b=0$, make the tame extension $b=\tau^{q_0-1}$ and write
$K'=k((\tau))$. Substitution $X=\tau Z$ gives
\[
Z^{q_0-1}+1+\tau^{q_0}Z^{2q_0-1}=0.
\]
The $q_0-1$ simple roots at $\tau=0$ lift to $K'$.
Together with zero, the corresponding roots of $M_b$ form the
hyperplane $W$ of roots of positive valuation.
The other $q_0$ roots reduce to $1$.
For one of them, write $\beta=1+y$. Its equation is
\[
(1+y)^{q_0-1}y^{q_0}+\tau^{q_0-1}=0,
\qquad v_\tau(y)=\frac{q_0-1}{q_0}.
\]
The denominator in this valuation forces
$[K'(\beta):K']\ge q_0$.
On the other hand, the reduction of $g_b$ at zero is
$X^{q_0-1}(X+1)^{q_0}$. Hensel factorization lifts these two
coprime factors, and the factor containing $\beta$ has degree
$q_0$. Hence $[K'(\beta):K']=q_0$.

The near-one roots are exactly $\beta+W$.
Since all elements of $W$ lie in $K'$, the field $K'(\beta)$ is
the splitting field over $K'$. Its Galois group consists of all
maps fixing $W$ pointwise and sending $\beta$ to $\beta+w$ for
$w\in W$. Restriction from the local compositum embeds this
group into the global geometric root group.
Its nonidentity elements are precisely the transvections whose
fixed hyperplane is $W$.

The Singer cycle acts regularly on hyperplanes.
Indeed, no nonidentity power $S^j$ fixes a nonzero vector, so
$S^j-I$ is invertible. Its dual therefore fixes no nonzero
functional. Over $\F_2$, each hyperplane is the kernel of a
unique nonzero functional, which proves the assertion.
Conjugating the subgroup obtained at zero now supplies every
transvection with every possible fixed hyperplane.
These include the elementary transvections, which generate
$\GL_R(2)$.
\end{proof}

\begin{lemma}\label{lem:app-overgroup}
A proper subgroup of $\GL_R(2)$ containing a Sylow $2$-subgroup
is contained in a proper parabolic subgroup.
\end{lemma}
\begin{proof}
Conjugate the subgroup so that it contains the upper unitriangular
group $U$. Over $\F_2$, this is also the upper triangular Borel
subgroup. Bruhat decomposition gives
\[
\GL_R(2)=\coprod_{w\in S_R}UwU.
\]
If $H$ contains $U$ and meets $UwU$, multiplying by elements of
$U$ on both sides shows that $w\in H$.

Fix a cut $1\le k<R$. Suppose a permutation $w\in H$ does not
preserve the first $k$ coordinates. There are indices
$i\le k<j$ such that $w(i)>k$ and $w(j)\le k$.
Conjugating $I+E_{ij}\in U$ by $w$ gives $I+E_{ab}\in H$,
where $a=w(i)\ge k+1$ and $b=w(j)\le k$.
If $a>k+1$, commute with $I+E_{k+1,a}\in U$ to obtain
$I+E_{k+1,b}$. If $b<k$, commute this element with
$I+E_{b,k}\in U$ to obtain $I+E_{k+1,k}$.
Thus crossing the cut gives its adjacent lower transvection.

If every cut is crossed by some permutation in $H$, then $H$
contains all adjacent lower transvections as well as $U$.
Elementary elimination then gives $H=\GL_R(2)$.
If $H$ is proper, some cut is crossed by none of its permutations.
Every permutation occurring in its Bruhat double cosets preserves
the corresponding proper initial subspace, as does $U$.
The whole subgroup $H$ therefore lies in that subspace's
parabolic stabilizer.
\end{proof}

\begin{theorem}\label{thm:app-monodromy}
If $r\ge2$ and $s\ge1$, the geometric root group of
$Q_{\boldsymbol u}$ is $\GL_{r+s}(2)$. In particular, $Y^-_{r,s}$
is geometrically integral.
\end{theorem}
\begin{proof}
Work over an algebraically closed field $k$ of characteristic two.
Consider the coefficient space of monic linearized polynomials
\[
M(X)=X^{2^R}+\sum_{i=0}^{R-1}a_iX^{2^i}
\]
subject to
\[
a_1=\cdots=a_{s-1}=0,\qquad
\sum_{i=s}^{R-1}a_i=1,\qquad a_0\ne0.
\]
This space has dimension $r$, and its root scheme is finite
\'etale because $M'=a_0$.
It contains the family $M_b$ of Lemma~\ref{lem:app-local}.
Pullback of the root cover to that family gives a subgroup of
the generic root group, so the generic group is $\GL_R(2)$.
We may now restrict to the dense open $a_s\ne0$ without changing
the generic field or group. The specialization to $M_b$ is made
before this restriction, since $a_s=0$ on that family.

After a purely inseparable extension of the coefficient field,
define
\[
P(X)=\bigl(M(X)/a_0+X\bigr)^{2^{-s}}.
\]
The linear terms in $M/a_0+X$ cancel, and all its remaining
exponents are divisible by $2^s$, so this is a polynomial.
It is linearized of degree $2^r$, its linear coefficient is
nonzero, and $P(1)=0$.
Conversely, write $P(X)=\sum_{j=0}^r c_jX^{2^j}$ with
$c_0c_r\ne0$ and $P(1)=0$. It arises from the coefficient family by
\[
a_0=c_r^{-2^s},\qquad
a_{s+j}=(c_j/c_r)^{2^s}\quad(0\le j<r).
\]
Thus the change to the coefficient space of $P$ is purely
inseparable. It leaves the separable splitting group of $M$
unchanged.

Factorizations
\[
P=f_{u_{r-1}}\circ\cdots\circ f_{u_0}
\]
correspond to complete flags in $\ker P$ whose first line is
$\langle1\rangle$.
To see the normalization, choose a vector $v_2$ representing the
next flag step and put $u_0=v_2^2+v_2$.
Then $u_0\ne0$ and $f_{u_0}(v_2)=1$.
At each subsequent step, apply the same construction to the image
of a representative under the preceding composition.
Changing the representative changes this image by zero or one,
so its value of $w^2+w$ is unchanged.
The last parameter is uniquely determined by the leading
coefficient of $P$. Conversely, the successive kernels of the
partial compositions recover the flag.
Both constructions are regular after an \'etale splitting base
change and descend to the coefficient space.
The parameter torus is therefore a finite \'etale flag cover.
Flags beginning with the specified first line are full flags in
an $(r-1)$-dimensional binary quotient, so its degree is
\[
d_r=\prod_{i=2}^{r-1}(2^i-1),
\]
with the empty product equal to one.

Let $K$ be the coefficient function field of $P$ after the
purely inseparable change, and let $L/K$ be the splitting field
of $M$. Let $E/K$ be the function-field extension of the parameter
torus, embedded with $L$ in a common algebraic closure of $K$.
Then $G=\Gal(L/K)=\GL_R(2)$ and $[E:K]=d_r$.
Over $E$ one has $P=F_{\boldsymbol u}$ and
$Q_{\boldsymbol u}=M/a_0$, so its root group is
$H=\Gal(LE/E)$.
Restriction identifies $H$ with a subgroup of $G$ and gives
\[
[G:H]=[L\cap E:K]\mid[E:K]=d_r.
\]
Here $E/K$ need not be Galois. Since $d_r$ is odd, the displayed
index is odd, so $H$ contains a Sylow $2$-subgroup of $G$.
By Lemma~\ref{lem:app-overgroup}, a proper $H$ would be contained
in a proper parabolic subgroup.

For $R\ne6$, the Bang--Zsigmondy theorem \cite{Zsigmondy}
provides a prime $p$ dividing $2^R-1$ and no $2^j-1$ with $j<R$.
The index of a maximal parabolic stabilizing a $k$-dimensional
subspace is
\[
\genfrac{[}{]}{0pt}{}{R}{k}_2
=\frac{\prod_{i=0}^{k-1}(2^{R-i}-1)}
       {\prod_{i=1}^{k}(2^i-1)}\qquad(1\le k<R).
\]
Its numerator is divisible by $p$ and its denominator is not.
Every proper parabolic is contained in a maximal one, so $p$
divides every proper parabolic index.
But $p$ does not divide $d_r$, whose factors have exponents less
than $R$. The index divisibility above therefore forces $H=G$.

It remains to treat $R=6$.
The maximal parabolic indices are $63,651,1395,651,63$.
For $(r,s)=(2,4),(3,3),(4,2)$, the flag degrees are respectively
$1,3,21$. Since $[G:H]$ divides the corresponding flag degree,
no maximal parabolic index can divide $[G:H]$. Hence $H=G$.

For the remaining pair $(r,s)=(5,1)$, specialize to
$u_0=\cdots=u_4=1$.
On the six-dimensional root space, the $2$-power Frobenius
operator is annihilated by
\[
p(T)=T(T+1)^5+1=T^6+T^5+T^2+T+1.
\]
This polynomial has no linear factor. Its remainders modulo the
irreducible quadratic and the two irreducible cubics are
\[
\begin{array}{c|c}
f(T)&p(T)\bmod f(T)\\ \hline
T^2+T+1&T\\
T^3+T+1&T^2+1\\
T^3+T^2+1&T
\end{array}
\]
and are all nonzero. A reducible polynomial of degree six has a
factor of degree at most three, so $p$ is irreducible.
The specialized Frobenius therefore acts irreducibly on the root
space and belongs to the arithmetic monodromy group $\Gamma$.

The group $\Gamma\le\GL_6(2)$ contains the geometric group $H$,
and hence a Sylow $2$-subgroup. A proper parabolic preserves a
nonzero proper subspace and cannot contain this irreducible
Frobenius element. Lemma~\ref{lem:app-overgroup} gives
$\Gamma=\GL_6(2)$.
Now $H$ is normal in $\Gamma$ and contains a Sylow subgroup,
so it contains a transvection and all its conjugates.
All binary transvections are conjugate in $\GL_6(2)$ and they
generate that group. Thus $H=\GL_6(2)$ as well.

In every case the geometric root group is $\GL_R(2)$.
It acts transitively on ordered independent triples, so
$Y^-_{r,s}$ is geometrically connected. Smoothness then implies
geometric integrality.
\end{proof}

\section{Ramification and genus of the one-factor cover}
\label{app:curve}

\begin{theorem}\label{thm:app-curve-genus}
Let $s\ge2$ and $Q=2^s$.
The curve $Y^-_{1,s}$ is smooth and geometrically connected.
Its smooth projective completion has genus
\[
g=Q^2-5Q+7,
\]
its geometric boundary has $(Q-2)(5Q-1)$ points, and
\[
\Bc(Y^-_{1,s})=7Q^2-21Q+16.
\]
In particular $Y^-_{1,2}$ has genus three and total compact Betti
number $44$.
\end{theorem}
\begin{proof}
Work over an algebraically closed field $k$ of characteristic two.
Multiplying the root equation by $u^Q$ and writing $b=u^Q$ gives
\begin{equation*}
M_b(X)=X^{2Q}+X^Q+bX.
\end{equation*}
We compute the ramification for the three-frame cover over the
$b$-line. Its pullback by $b=u^Q$ is the original cover.
The induced map between the covers is a finite universal
homeomorphism. It preserves geometric components and induces an
isomorphism on \'etale cohomology \cite{Stacks}.
On the projective normalizations, the induced map on each
corresponding component is finite and purely inseparable.
These normalized projective curves are smooth because $k$ is
algebraically closed. Such a map factors as an iterate of
relative Frobenius followed by an isomorphism, and therefore
preserves genus \cite{StacksGenus}.
It also gives a bijection on geometric boundary points.
The genus and boundary count over the $b$-line therefore give
those of $Y^-_{1,s}$.

For $b\ne0$, the polynomial $M_b$ is separable and additive.
Its root space $V$ has binary dimension $s+1$, and its frame
cover is finite \'etale over $\mathbb G_m$.
Thus the affine cover is smooth, and only zero and infinity
can ramify in its projective completion.

\smallskip\noindent
\emph{Inertia at zero.}
Put $b=\tau^{Q-1}$.
Substituting $X=\tau Z$ into $M_b(X)/X$ gives
\[
\tau^QZ^{2Q-1}+Z^{Q-1}+1=0.
\]
The $Q-1$ simple roots of $Z^{Q-1}=1$ lift by Hensel's lemma.
The corresponding small roots lie in $k((\tau))$ and have
$\tau$-valuation one. Together with zero they form an additive
hyperplane $W\subset V$.
The other $Q$ roots reduce to one.
For one of them, write $\beta=1+\delta$. Then
\[
\delta^{2Q}+\delta^Q+\tau^{Q-1}(1+\delta)=0,
\qquad v_\tau(\delta)=\frac{Q-1}{Q}.
\]
The valuation forces $[k((\tau))(\beta):k((\tau))]\ge Q$.
The near-one factor supplied by Hensel factorization has degree
$Q$, giving the reverse inequality. Hence the degree is exactly
$Q$. Its roots are $\beta+W$, so
$L=k((\tau))(\beta)$ is already the splitting field over
$k((\tau))$. Its Galois group consists of translations by $W$.

The tame field $k((\tau))$ also lies in the splitting field over
$k((b))$. Indeed, a nonzero small root has $b$-valuation
$1/(Q-1)$, and its Hensel factor has degree $Q-1$.
It therefore generates a tame extension of degree $Q-1$.
Over the algebraically closed residue field, the unique such
tame extension in the chosen algebraic closure is $k((\tau))$.
The full inertia group has order $Q(Q-1)$, with normal wild
subgroup $W$ and cyclic quotient of order $Q-1$.

The leading coefficients of the small roots identify $W$ with
the additive group of $\F_Q$. Under this identification, the
tame quotient acts by multiplication by $\F_Q^\times$.
Taking the odd-order part of a lift of a quotient generator gives
a complement to $W$. Thus
\[
I_0=W\rtimes\F_Q^\times\simeq\operatorname{AGL}_1(Q).
\]
Averaging an outside vector over the odd-order complement gives
an outside vector fixed by that complement. Denote this vector by $\beta$ and again put $\delta=\beta-1$.
The new $\beta$ differs from the original choice by an element
of $W$, so $v_\tau(\delta)=(Q-1)/Q$ is unchanged.
In coordinates $V=W\oplus\F_2\beta$, the inertia action is
\[
(w,e)\longmapsto(aw+ec,e),\qquad
a\in\F_Q^\times,\quad c\in\F_Q.
\]

Normalize the valuation on $L$.
Then $v_L(\tau)=Q$, $v_L(\delta)=Q-1$, and
$\pi=\tau/\delta$ is a uniformizer.
For every nonidentity wild translation $\beta\mapsto\beta+w$,
one has $v_L(w)=Q$ and
\[
v_L(\sigma(\pi)-\pi)
=v_L\!\left(\frac{\tau w}{\delta(\delta+w)}\right)=2.
\]
Therefore the lower ramification filtration is
\begin{equation}\label{eq:app-ramification}
I_1=W,\qquad I_i=1\quad(i\ge2).
\end{equation}
The local different exponent of the splitting field is
$(|I_0|-1)+(|I_1|-1)=Q^2-2$.

\smallskip\noindent
\emph{Infinity and connectedness.}
The nonzero roots satisfy
\[
X^{2Q-1}+X^{Q-1}+b=0.
\]
Set $N=2Q-1$, make the extension $b^{-1}=\pi^N$, and put
$X=\pi^{-1}Z$. The equation becomes
\[
Z^N+\pi^QZ^{Q-1}+1=0.
\]
Its reduction has $N$ distinct roots, all of which lift to
$k((\pi))$. Each $X$-root has valuation $-1/N$ over
$k((b^{-1}))$, so the splitting field has degree exactly $N$.
The inertia group is tame cyclic of order $2Q-1$ and acts
regularly on the nonzero roots. It is a Singer subgroup of
$\GL(V)$.

At zero, the nonzero translations by $W$ are all the
transvections with fixed hyperplane $W$.
The Singer subgroup is transitive on hyperplanes, so conjugation
gives every binary transvection. These generate $\GL(V)$.
Thus the geometric root group is $\GL_{s+1}(2)$.
It is transitive on ordered independent triples, proving that
the frame cover is geometrically connected. Its degree is
\[
D=(2Q-1)(2Q-2)(2Q-4)
=4(Q-1)(Q-2)(2Q-1).
\]

\smallskip\noindent
\emph{Inertia orbits and Riemann--Hurwitz.}
There are
\[
D_W=(Q-1)(Q-2)(Q-4)
\]
ordered independent triples contained in $W$.
The wild group fixes each of these triples and acts freely on
every other triple, because a nontrivial translation moves
every vector outside $W$. Hence
\[
\#(I_1\text{-orbits})=D_W+(D-D_W)/Q.
\]
On triples in $W$, the full inertia action factors through
$\F_Q^\times$ and is free for that quotient.
For a triple not contained in $W$, its three-dimensional span
meets $W$ in dimension two. An element fixing the triple therefore fixes
a nonzero vector of $W$, forcing its scalar $a$ to be one.
Fixing an outside vector then forces its translation $c$ to be
zero. Thus full inertia acts freely on the outside triples, and
\[
b_0=\#(I_0\text{-orbits})
=\frac{D_W}{Q-1}+\frac{D-D_W}{Q(Q-1)}
=(Q-2)(Q+3).
\]
At infinity the Singer group acts freely on frames, so
\[
b_\infty=\frac{D}{2Q-1}=4(Q-1)(Q-2).
\]
We also have
\[
D-D_W=7Q(Q-1)(Q-2).
\]

For a permutation cover of degree $D$, the contribution of a
branch point to the different is
\[
\sum_{i\ge0}\frac{|I_i|}{|I_0|}
\bigl(D-\#(I_i\text{-orbits})\bigr),
\]
by the conductor--discriminant formula \cite{SerreLF}.
Using \eqref{eq:app-ramification}, the contribution at zero is
$D-b_0+(D-D_W)/Q$, and the tame contribution at infinity is
$D-b_\infty$.
Riemann--Hurwitz gives
\[
2g-2=-b_0-b_\infty+7(Q-1)(Q-2)
=2(Q-2)(Q-3).
\]
Therefore $g=Q^2-5Q+7$, and the boundary has
\[
b_0+b_\infty=(Q-2)(5Q-1)
\]
geometric points.
For a smooth connected affine curve with this nonempty boundary,
\[
\dim H_c^1=2g+b_0+b_\infty-1,\qquad \dim H_c^2=1,
\]
and the other compact cohomology groups vanish.
Thus $\Bc=2g+b_0+b_\infty=7Q^2-21Q+16$.
\end{proof}

\section{Examples of short congruence relations}\label{sec:examples}

\subsection{Fibonacci parameters}

Consecutive Fibonacci numbers give explicit primitive relations to
which the signed criterion applies.

\begin{corollary}\label{cor:Fibonacci}
Let $\Fib_j$ denote the Fibonacci numbers, with $\Fib_0=0$ and
$\Fib_1=1$. If $h\ge17$ is odd and $3\nmid h$,
then $F_{\Fib_{h-2}}$ is not APN over $\F_{2^{\Fib_h}}$.
\end{corollary}
\begin{proof}
Put $n=\Fib_h$, $t=\Fib_{h-2}$, and choose the odd integer $j$ nearest
to $h/2$:
\[
j=(h+1)/2\quad(h\equiv1\pmod4),\qquad
j=(h-1)/2\quad(h\equiv3\pmod4).
\]
Set $r=\Fib_j$ and $s=\Fib_{h-j}$.
The indices $j,h-j$ are consecutive, so $\gcd(r,s)=1$.
The elementary Fibonacci determinant identity gives, since $j$
is odd,
\[
\Fib_j\Fib_{h-2}+\Fib_{h-j}=\Fib_{j-2}\Fib_h.
\]
Thus $rt\equiv-s\pmod n$.
For the two starting classes the costs are
\[
\begin{array}{c|r|r|r|r}
h&n&r&s&24r+18s+22\\
\hline
17&1597&34&21&1216\\
19&4181&34&55&1828.
\end{array}
\]
Increasing $h$ by four increases both smaller indices by two.
Each of $r,s$ grows by a factor less than three, whereas
$\Fib_{h+4}>5\Fib_h$. The strict cost inequality therefore persists.
Apply the negative criterion.
The exclusion of $3\mid h$ ensures that $n$ is odd.
\end{proof}

\subsection{A nonprimitive relation}\label{sec:composite}

The following family shows why the signed criterion must also
treat nonprimitive relations in composite degrees.

\begin{proposition}
\label{prop:composite-lattice}
Let $k$ be a positive odd integer and put $n=9k$, $t=3k-1$.
Then $\gcd(n,t)=\gcd(n,t-1)=1$ and $(3,3)\in\Lambda_{n,t}$.
Every nonzero lattice vector $(r,s)$ that is primitive in
$\mathbb Z^2$ satisfies
\[
24|r|+18|s|\ge6n.
\]
\end{proposition}
\begin{proof}
A common divisor of $n,t$ divides three but cannot divide
$3k-1$. A common divisor of $n,t-1$ divides six, and oddness
of $n$ and $3k-2\not\equiv0\pmod3$ rule it out.
Also $3t+3=n$, proving the short nonprimitive relation.

Since $t=n/3-1$, the lattice condition is
\[
s-r\equiv-rn/3\pmod n.
\]
If $3\nmid r$, it forces $|s-r|\ge n/3$.
If $3\mid r$, then $s-r$ is a multiple of $n$.
The zero multiple would give $s=r$ and a common factor three,
contrary to primitivity; hence $|s-r|\ge n$.
In either case
$24|r|+18|s|\ge18(|r|+|s|)\ge18|s-r|\ge6n$.
\end{proof}

The short relation $(3,3)$ cannot be divided by three in
$\Lambda_{n,t}$, since $t+1=n/3$ is not zero modulo $n$.
Keeping this common factor gives the following application.

\begin{theorem}\label{thm:composite-family}
For every odd $k\ge3$, the function
$X^{2^{3k-1}-1}$ over $\F_{2^{9k}}$ is not APN.
\end{theorem}

\begin{proof}
The relation $-3t-3=-n$ has $r=s=d=3$. Apply
Theorem~\ref{thm:noncoprime} to $Y^-_{3,3}$, with
\[
B\le C=\binom{24}{3}4^{25}<2^{61}.
\]
The sufficient inequality $2^{9k}>(C-1)^6$ holds for every
odd $k\ge41$, since $9k\ge369>366$.
Proposition~\ref{prop:family-certificates} treats the remaining
odd values $3\le k\le39$.
\end{proof}

The value $k=1$ gives $(n,t)=(9,2)$ and is an APN case.

\end{document}